\documentclass{article}
\usepackage{graphicx} 

\usepackage[a4paper]{geometry}

\usepackage[backend=biber, 
sorting=nyt,
style=alphabetic,
maxbibnames=99,
maxalphanames=4,
minalphanames=4]{biblatex}
\usepackage{authblk}

\title{\vspace*{-13mm}
Boundary and Singularities of Shallow Monomial Networks}
\author[1]{Thomas Grill}
\author[1]{Kathl{\'e}n Kohn}
\author[2]{Giovanni Luca Marchetti}

\usepackage{amsmath}
\usepackage{amssymb}
\usepackage{amsthm}

\usepackage[shortlabels]{enumitem}

\usepackage{hyperref}

\usepackage{pgfplots}
\pgfplotsset{compat=1.18}
\usepgfplotslibrary{groupplots}
\usepgfplotslibrary{fillbetween}

\newcommand{\lineStrengthPic}{1.5pt}
\usepackage[dvipsnames]{xcolor}

\usepackage{tikz}
\usetikzlibrary{positioning}
\usetikzlibrary{arrows.meta}

\usetikzlibrary{cd}

\newcommand{\NNscale}{0.65} 
\newcommand{\NNnodesize}{0.9cm} 
\newcommand{\NNarrowscale}{0.9} 
\newcommand{\dotscaling}{2}
\tikzset{
    neuron/.style= {
    circle, draw,
    minimum size=\NNnodesize
    },
    NN/.style = {
    >={Stealth[scale=\NNarrowscale]},
    transform shape,
    scale=\NNscale
    }
}

\newtheorem{theorem}{Theorem}[section]
\newtheorem{lemma}[theorem]{Lemma}
\newtheorem{proposition}[theorem]{Proposition}
\newtheorem{corollary}[theorem]{Corollary}

\theoremstyle{definition}
\newtheorem{definition}[theorem]{Definition}
\newtheorem{example}[theorem]{Example}
\newtheorem{construction}[theorem]{Construction}

\theoremstyle{remark}
\newtheorem{remark}[theorem]{Remark}
\newtheorem{remarks}[theorem]{Remarks}

\newlist{thmenum}{enumerate}{1}
\setlist[thmenum,1]{
    label = \textnormal{(\roman*)}
}

\newcommand{\ZarClosure}[1]{\overline{#1}^{Zar}}
\newcommand{\EuclClosure}[1]{\overline{#1}^{Eucl}}
\newcommand{\Real}{\mathbb R}
\newcommand{\Veronese}[2]{\mathcal{V}_{#1}^{#2}} 
\newcommand{\Proj}{\mathbb{P}}
\newcommand{\Sym}{\operatorname{Sym}}
\newcommand{\Osculating}[3]{\operatorname{Osc}^{#1}_{#2}\,{#3}}
\newcommand{\Spec}{\operatorname{Spec}}
\newcommand{\ev}{\operatorname{ev}}

\newcommand{\EpsInterval}{\,]-\varepsilon,\varepsilon[}
\newcommand{\Mcal}{\mathcal M}
\newcommand{\rk}{\operatorname{rk}}
\newcommand{\brk}{\underline{\rk}}
\newcommand{\Span}{\operatorname{span}}
\newcommand{\homSpec}{\operatorname{Proj}}

\newcommand{\miniHeading}[1]{%
  \par
  \addvspace{0.5\baselineskip}%
  \noindent
  \textbf{#1.}\nobreak\hspace{0.5em}%
  \ignorespaces
}

\affil[1]{\footnotesize
Department of Mathematics, KTH Royal Institute of Technology, Stockholm}
\affil[2]{AI4S AB, Stockholm}

\date{\vspace*{-5mm}\footnotesize \today}

\begin{document}

\maketitle

\vspace*{-6mm}
\begin{abstract}
The neuromanifold of a neural network is the set of all functions the network can parametrize.
Despite its name, the neuromanifold typically has singular and boundary points. We investigate the neuromanifolds of shallow, single-output multilayer perceptrons with monomial activation functions.
In particular, we show that those neuromanifolds are typically not Euclidean closed, which is the underlying geometric reason for parameter explosion during training. 
We fully characterize both the boundary and singular points of the neuromanifolds, for sufficiently large degree of the monomial activation. 
Each neuromanifold is a semi-algebraic set that is the union of proper $k$-secants of a Veronese variety. 
We show that its only singular points are those coming from $(k-1)$-secants, 
and we provide our boundary description in terms of osculating spaces of the Veronese variety.
The boundary points inside the neuromanifold agree with its singular points.
Interpreting the points on the neuromanifolds as rank-$k$ tensors, the singular points correspond to tensors of rank less than $k$, while the boundary points outside the neuromanifold are precisely the tensors of border rank at most $k$ and rank greater than $k$.  
Moreover, we propose a general framework to study whether neural networks prefer their boundary or singular points.
We carry out such an analysis on a width-two MLP as a case study and show that it indeed prefers its boundary parts. 
\end{abstract}

{\small \tableofcontents}

\section{Introduction}
The set of functions parametrized by a neural network is called its \emph{neuromanifold} \cite{amari2001geometrical}.
It is a known phenomenon that neuromanifolds are often not closed, which means that there exist sequences of parameters giving rise to a converging sequence of functions (in some norm) whose limit in function space cannot be parametrized by the network exactly. 
This has been studied in \cite{PetersenRaslanVoigtlaender2021,NonclosednessOfNNInSobolevSpaces} in the case of $L^p$ and Sobolev norms.
That phenomenon is the underlying geometric reason for parameter explosion during network training: 
When training (initialized at a function inside the neuromanifold) approaches a function on its boundary that does not lie on the neuromanifold itself, the parameters necessarily have to diverge. 
There have been no previous systematic studies under which conditions neuromanifolds are non-closed and which precise functions can be approached but not expressed by a fixed network. 
We provide a first systematic characterization answering these questions for shallow, single-output multilayer perceptrons (MLPs) without bias terms and with monomial activation functions.

Our choice of monomial activations brings several advantages. 
First, the linear span of the neuromanifold is a finite-dimensional vector space. 
On that space, all norms are equivalent.
In contrast, for any non-polynomial activation, the linear span of the neuromanifold has infinite dimensions \cite[Thm. 1]{leshno1993multilayer} and thus the choice of a relevant norm is more subtle. 
Second, in the case of polynomial activations, the neuromanifold is a semi-algebraic set.
This allows us to define its \emph{relative boundary} as its boundary in the Euclidean topology on its Zariski closure. 
This is a more granular object than the usual topological boundary for sub-dimensional sets, which simply agrees with its whole closure (see Section \ref{sec:setup}).
Third, monomial activations enable us to study neuromanifolds with the perspectives and techniques from algebraic geometry and tensors (see Section \ref{subsect: 3 Lives}), as promoted by the field of \emph{neuroalgebraic geometry} \cite{marchetti2025algebra}.

The first main result of this article is a description of the relative boundary of neuromanifolds of shallow, single-output, bias-free MLPs with a monomial activation of sufficiently large degree (see Section \ref{sec:boundary}). 
We distinguish between the boundary points that lie inside vs. outside of the neuromanifold. 
The boundary points on the outside can cause parameter explosion during training, as mentioned above. 
We show that the boundary points inside the neuromanifold are functions that can be parametrized by subnetworks.\footnote{Note that, under the usual topological boundary of sub-dimensional sets, every point of the set would be a boundary point, while our definition of relative boundary points allows us to identify special boundary points that lie on the set.} 
Those subnetwork functions are known to be precisely those functions where the network parametrization map (sending network weights to functions) has fibers of larger dimension than expected \cite{finkel2025activation}.
The subnetwork functions are also precisely the critical values of the network parametrization map \cite{kohn2026singular}. The latter are the network functions of interest in singular learning theory as they can impact the training and generalization behaviour of the network \cite{slt,shahverdi2026learning}.

Our second main result is a full characterization of the singular locus of the neuromanifold (see Section \ref{sec:sing}). More formally, we show that the points on the neuromanifold that are singular in the neuromanifold's Zariski closure are precisely the subnetwork functions. 
In other words, a point on the neuromanifold is a boundary point if and only if it is singular. 

Furthermore, we propose a general framework, based on Voronoi cells, to prove whether a given network architecture is implicitly biased to a set of subnetworks (see Section \ref{sec:voronoi}).
We showcase our framework for a shallow, single-output MLP of width two, proving that this architecture is indeed implicitly biased to its boundary points.
This has been debated in the literature \cite{ribot2026neural,shahverdi2026learning}, with \cite{ribot2026neural} claiming that static geometry cannot explain a bias to subnetworks. 
We oppose this claim and suggest that the authors of \cite{ribot2026neural} neglected the effect of the parametrization of the neuromanifold,  which is crucial as network training is performed in parameter space. 
Still, we wish to stress that our framework only addresses the static loss landscape of neural networks, while dynamics play of course a crucial role in the understanding of deep learning. 
For instance, a dynamics phenomenon related to our work is that it has been argued that networks tend to find channels to infinity along which multiple neurons overlap while their weights diverge \cite{martinelli2025flat}. In practice, neural networks still appear to converge to a flat minimum with finite parameters, since gradient descent gets stuck at the so-called \emph{edge of stability}~\cite{cohen2021gradient}.

Our result on the singular loci of neuromanifolds is interesting in its own right, namely for the study of singularities of secant varieties of Veronese varieties. 
The neuromanifold of a shallow, bias-free MLP with $n$ input neurons, $k$ hidden neurons, one output neuron, and activation $\sigma(x)=x^d$ is the union of all $k$-secants of the affine cone over the real Veronese variety that is the embedding of $\mathbb{P}^{n-1}$ via the $d$-th Veronese embedding (see Section \ref{subsect: 3 Lives}). 
Put more shortly, the neuromanifold is the semi-algebraic, affine analog of the classical complex, projective secant variety of the Veronese variety. 
The singular loci of those secant varieties are not fully understood \cite{FurukawaHan2025}. 
There are known families of singular loci, but a full characterization of the singular points is only known when at least one of $n$, $k$ or $d$ is small (see Section \ref{sec:sing} for more details).
Our result gives a full characterization of the singular points on the neuromanifold for arbitrary $n$ and $k$ when $d$ is sufficiently large.
We wish to point out that our result does not fully classify the singular locus of the neuromanifold's Zariski closure (which is the real affine secant variety); it only addresses the points that lie on the semi-algebraic set that is the union of proper $k$-secants. 

We can also be interpret our results from the perspective of tensors: 
The neuromanifold is the set of symmetric order-$d$ tensors on $\mathbb{R}^n$ of real Waring rank at most $k$ (see Section \ref{subsect: 3 Lives}).
In this language, the Euclidean closure of the neuromanifold is the set of tensors of real Waring border rank at most $k$. 
The points on the neuromanifold that are singular (or equivalently boundary points) are precisely those with real Waring rank at most $k-1$. 

\miniHeading{Relation to Neuroalgebraic Geometry Literature} 
The systematic study of algebraic neural networks has been promoted by the field of neuroalgebraic geometry \cite{marchetti2025algebra}, which connects geometric properties of (semi-)algebraic neuromanifolds to deep learning concepts.
Commonly studied properties are, for instance, dimension and degree of the neuromanifold as measures of expressivity and sample complexity
\cite{Expresivity_Kileel_Trager_Bruna, massarenti2025alexander,zhang2025covering} or the critical points of the neuromanifold's parametrization by network weights and their influence on network training \cite{trager2020pure}.
In particular, singularities of neuromanifolds and their role for implicit bias to subnetworks have been discussed in various works \cite{marchetti2025algebra,shahverdi2026learning,ribot2026neural,kohn2026singular,dahlgren2026polynomial,shahverdi2024geometryoptimizationpolynomialconvolutional,henry2025geometry}.
However, that literature has largely disregarded the similar role of boundary points (except in the special setting of linear convolutional networks \cite{kohn2024function,KohnMerkhMontufarTrager2022}), which is why this article puts the boundary in the spotlight. 
Interestingly, neuromanifolds of nonlinear monomial convolutional networks are Zariski closed \cite{shahverdi2024geometryoptimizationpolynomialconvolutional} and thus have empty boundary, while the boundary of monomial MLPs is nontrivial as we see in this article.

Various kinds of neural network architectures have been analyzed from the perspective of neuroalgebraic geometry, e.g., MLPs \cite{chang2026linear,kohn2026linear,arjevani2026geometry,alexandr2026robustness,dao2026minimal,finkel2025activation,massarenti2025alexander}, convolutional networks \cite{shahverdi2026learning,shahverdi2025algebraic,shahverdi2024geometryoptimizationpolynomialconvolutional}, ResNets \cite{dahlgren2026polynomial}, attention networks \cite{henry2025geometry,alexandr2026algebraic}, group-equivariant architectures \cite{hendi2026geometry,kohn2025geometry}. 
In particular, the singular locus of neuromanifolds of polynomial convolutional networks is fully understood \cite{shahverdi2024geometryoptimizationpolynomialconvolutional,shahverdi2026learning}, while for MLPs only partial results are known \cite{shahverdi2026learning,kohn2026singular} and a full classification of singularities is still missing. We resolve this question for shallow, single-output, monomial MLPs with a sufficiently large activation degree. 

Finally, it has been debated whether and in which sense neural networks prefer their subnetworks \cite{ribot2026neural,shahverdi2026learning}. To answer such questions from a non-dynamic viewpoint, we propose a Voronoi-cell based framework that carefully distinshuishes between global minima, local minima, and critical points in both parameter and function space.

\section{The Three Lives of the Neuromanifold}
\label{subsect: 3 Lives}
In this section, we formally introduce neuromanifolds and subnetworks of MLPs. We then explain -- in the case of shallow, single-output, bias-free, monomial MLPs --  how their neuromanifolds can be interpreted via  secant varieties of Veronese varieties on the one hand and via symmetric tensors of bounded real Waring rank on the other hand. 

\subsection{Multilayer Perceptrons}
\begin{definition}
    Let $n_0,\dots, n_L$ be positive integers. A \emph{multilayer perceptron (MLP)} without bias terms and with \emph{activation} $\sigma: \Real \to \Real$ and \emph{layer widths} $(n_0,\dots,n_L)$ is a parametric function
    \begin{equation*}
    \begin{aligned}
        f:\Real^{n_0}\times (\Real^{n_L\times n_{L-1}}\times\dots\times \Real^{n_1\times n_{0}})&\longrightarrow \Real^{n_L},\\
        (x; W_{L},\dots,W_1)\,&\longmapsto\, W_L\,\sigma\left(W_{L-1}\cdots \sigma(W_1x)\cdots\right),
    \end{aligned}
    \end{equation*}
    where $\sigma$ is applied componentwise to the vectors in $\Real^{n_i}$.
    Given \emph{weights} $\mathbf W =(W_L,\dots,W_1)$, we write $f_\mathbf W:\Real^{n_0}\to\Real^{n_L}$  for the parametrized function.
    We say that the MLP is:
    \begin{itemize}
        \item \emph{shallow} when $L=2$,
        \item \emph{single-output} when $n_L=1$, and 
        \item \emph{monomial} when $\sigma(z) = z^d$ for some positive integer $d$.
    \end{itemize}
\end{definition}

\smallskip
\noindent 
When $\sigma(z) = z^d$, then $f$ is a polynomial mapping that is homogeneous of degree $d^{L-1}$ in $x$ and of degree $d^{L-i}$ in the entries of the weight matrices $W_i$.
Hence, the \emph{network parametrization map}
\begin{align*}
    \hat\varphi: \Real^{n_L\times n_{L-1}}\times\dots\times \Real^{n_1\times n_{0}} \longrightarrow (\Real[x_1,\ldots,x_{n_0}]_{d^{L-1}})^{n_L} \cong (\Real^{N+1})^{n_L}, \; 
    \mathbf W  \longmapsto f_{\mathbf W}
\end{align*}
where $N:=\binom{n_0-1+d^{L-1}}{n_0-1}-1$, 
is polynomial. 
Since this map is homogeneous, it induces a rational map 
\begin{equation*}
    \varphi: \Proj(\Real^{n_L\times n_{L-1}})\times\dots
    \times \Proj(\Real^{n_1\times n_{0}})\dashrightarrow(\Proj^{N})^{n_L}.
\end{equation*}

\begin{definition} \label{def:nmf}
    The \emph{(affine) neuromanifold} of the MLP with activation $\sigma(z) = z^d$ and layer widths $(n_0,\dots,n_L)$ is $$\hat\Mcal_{(n_0,\dots,n_L),d} := \operatorname{im}(\hat \varphi)\subset (\Real^{N+1})^{n_L}.$$
    The \emph{projective neuromanifold} is
    $ \Mcal_{(n_0,\dots,n_L),d} := \operatorname{im}(\varphi)\subset (\Proj^N)^{n_L}$.
    When the widths and activation degree are clear from context, we usually just write $\hat{\Mcal}$ and $\Mcal$, respectively. 
    Their Zariski closures inside $(\Real^{N+1})^{n_L}$ and $(\Proj^N)^{n_L}$, respectively,  are called \emph{(projective) neurovariety}.
\end{definition}

\smallskip
\noindent
By the Tarski-Seidenberg theorem, the neuromanifolds of monomial MLPs are semi-algebraic sets; that is, they can be described by a collection of polynomial equalities and inequalities.

Next, we introduce the notion of a subnetwork that will play an important role in terms of singularities and boundary of the neuromanifold. 
We follow Definition 3 from \cite{kohn2026singular}.
\begin{definition}
\label{def:subnet}
Let $\mathbf W=(W_L,\dots,W_1)$ be the weights of a monomial MLP with layer widths $(n_0,\dots,n_L)$.
We call the weights $\mathbf W$ a \emph{subnetwork} if there is some $0<j<L$ that satisfies one of the following:
\begin{itemize}
    \item a neuron in the $j$-th layer has vanishing outgoing weights, i.e., $W_{j+1}$ has a zero column;
    \item two neurons in the $j$-th layer are proportional, i.e., $W_j$ has two proportional rows.
\end{itemize}
\end{definition}

\noindent
If $\mathbf W$ is a subnetwork, then removing neurons with vanishing outgoing weights and merging neurons with proportional incoming weights (using that $\sigma(\lambda z)=\lambda^d\sigma(z)$) yields an MLP with a smaller architecture that defines the same function $f_\mathbf W$.
This means that $f_\mathbf W$ belongs to the image of the natural embedding of a neuromanifold with smaller layer widths into $\hat\Mcal_{(n_0,\dots,n_L),d}$.

\smallskip\noindent
\textit{Convention.}
As we focus on shallow, single-output MLPs, we usually denote the network architecture as $(n,k,1)$, where $n,k\geq 2$ are the widths of the input and the hidden layer; see Figure~\ref{Fig: shallow FC Network (n,k,1)}.
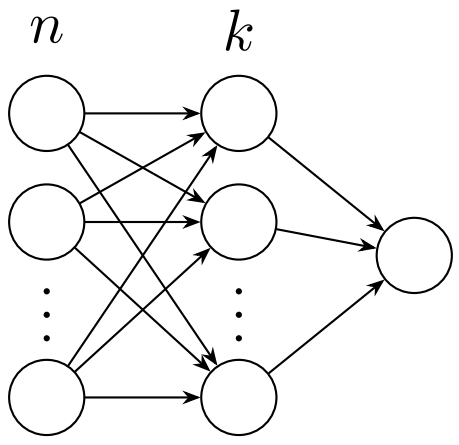
\begin{figure}[ht]
\centering
    \begin{tikzpicture}[NN, scale = 0.85,>={Stealth[scale=\NNarrowscale*0.8]}]

    \node[neuron] (H1) at (2.3,1.7) { };
    \node[neuron] (H2) at (2.3,0.4) { };
    \node at (2.3,-0.5) {\scalebox{\dotscaling}{$\vdots$}};
    \node[neuron] (H3) at (2.3,-1.7) { };
    
    \node[neuron] (O) at (4.4,0) {};

    \node (DI) at (0,2.7) {\scalebox{\dotscaling}{$n$}};
    \node (DH) at (2.3, 2.7) {\scalebox{\dotscaling}{$k$}};

    \node[neuron] (I1) at (0,1.7) { };
    \node[neuron] (I2) at (0,0.4) { };
    \node at (0,-0.5) {\scalebox{\dotscaling}{$\vdots$}};
    \node[neuron] (I3) at (0,-1.7) { };
    
    \foreach \i in {I1,I2,I3}
      \foreach \j in {H1,H2,H3}
        \draw[->] (\i) -- (\j);
    
    \foreach \j in {H1,H2,H3}
        \draw[->] (\j) -- (O);
    
    \end{tikzpicture}
    \caption{Shallow MLP with layer widths $(n,k,1).$}
\label{Fig: shallow FC Network (n,k,1)}
\end{figure}

\subsection{Veronese and Secant Varieties}
\label{subsect: Veronese and Secants}
A good reference for Veronese varieties, their interpretation as symmetric tensors and the connection between secant varieties to Veronese varieties and the (Waring) rank of symmetric tensors is for example
\cite[Chapter 2]{BernardiCarliniCatalisanoGimiglianoOneto2018}. 
In this section, we fix our conventions and notation.

Let $V$ be an $n$-dimensional vector space over a field $\mathbb{K}$, which will be either $\mathbb R$ or $\mathbb{C}$ for us.
We  denote by $\Sym^*(V)$ the symmetric algebra on $V$ and by $\Sym^d(V)$ its homogeneous degree-$d$ part. The following facts are well known:
\begin{itemize}[itemsep = 1pt, topsep = 5pt]
    \item $\Sym^1(V)\cong V$.
    \item $\dim_{\mathbb{K}}(\Sym^d(V)) = \binom{n-1+d}{d}$.
    \item Choosing a basis for $V$ yields a ring-isomorphism $\Sym^*(V)\cong \mathbb{K}[x_1,\dots,x_n]$.
    \item Choosing a basis for $V$ yields also a basis for every $\Sym^d(V)$ and induces isomorphisms $\Proj(\Sym^d(V))\cong \Proj^N$,
    where $N=\binom{n-1+d}{d}-1$.
\end{itemize}
The power map $V\to\Sym^d(V),\, f\mapsto f^d$ induces a well-defined map on projectivizations 
$$\nu_d:\Proj(V)\to\Proj(\Sym^d(V)).$$ 
\begin{definition}
The $(n-1)$-dimensional $d$-uple  \emph{Veronese variety} is 
$$\Veronese{n-1}{d} := \mathrm{im}(\nu_d) =  \{[f^d]\mid0\neq f\in V\}.$$    
\end{definition}

\smallskip \noindent
We will interpret the neuromanifold of shallow monomial MLPs in terms of secant varieties of Veronese varieties. 
The secant varieties  of an arbitrary projective variety $X\subset\Proj^N$ (over $\mathbb{K} \in \{ \Real, \mathbb{C}\}$) are defined as follows:
Given an integer $k>0$, consider the incidence set 
    $$\mathcal{I}=\{(x_1,\dots,x_k; p)\in X^k\times \Proj^N\mid p\in\langle x_1,\dots,x_k\rangle\}$$ and the canonical projection onto  the last factor $\pi:\mathcal{I}\to \Proj^N$. Here, $\langle\cdots\rangle$ denotes the smallest projective subspace of $\Proj^N$ containing the points.
\begin{definition}
    We write $\sigma_{k,\mathbb{K}}^0(X) := \mathrm{im}(\pi)$ for the set  of points on projective subspaces of $\Proj^N$ that are spanned by $k$ points of $X$. Its Zariski closure inside $\Proj^N$ is the \emph{$k$-th secant variety of X}, denoted by $\sigma_{k,\mathbb{K}}(X)$.
\end{definition}

\noindent
When the field is clear from the context, we often omit the index $\mathbb{K}$ and simply write $\sigma_k^0$ and $\sigma_k$.

\begin{remark}
\label{rem:Real secant lines}
    When $X$ is a complex variety and its $\Real$-points $X_\Real$ are Zariski dense in $X$, the set 
    $\sigma^0_{k,\mathbb{R}}(X_\Real)$ of real points on secants spanned by points of $X$ with real coordinates is Zariski dense in $\sigma_{k,\mathbb{C}}(X)$ (\cite{SeigalSturmfels2017}).
    Observe that in general $\sigma^0_{k,\mathbb{R}}(X_\Real)\subsetneq\sigma_{k,\mathbb{C}}^0(X)\cap\Proj^N_\Real$, i.e., secants through non-real points can still contain real points.
\end{remark}

The projective neuromanifold of an MLP as in Figure \ref{Fig: shallow FC Network (n,k,1)} with monomial activation is precisely the union of the $k$-secants of a real Veronese variety \cite[Remark 1.2]{massarenti2025alexander}.
To see this, take weights $\mathbf{W}=(W_2,W_1)\in\Real^{1\times k}\times\Real^{k\times n}$ and denote by $W_1[i,:]\in \Real^{1\times n}$ the $i$-th row of $W_1$, so the incoming weights of the $i$-th hidden neuron. Then, we can rewrite the parametrized network function as
\begin{equation*}
    f_\mathbf{W}(x)=\sum_{i=1}^k W_2[i]\,\left(W_1[i,:]\,x\right)^d.
\end{equation*}
The $i$-th hidden neuron encodes a linear form $W_1[i,:]x =:\ell_i$. When the linear form is nonzero, we can think of it as a point $p_i\in\Proj_\Real^{n-1}$. 
Applying the activation function amounts to mapping $p_i\in\Proj_\Real^{n-1}$ to  $\nu_d(p_i)=[\ell_i^d]\in\Veronese{n-1}{d}$.
The weights $W_2$ of the last layer now choose a point $$\varphi(\mathbf{W}) = \big[\sum_{i=1}^kW_2[i]\, \ell_i^d \, \big]\in\langle\nu_d(p_1),\dots,\nu_d(p_k)\rangle\subset\sigma_{k,\Real}^0(\Veronese{n-1}{d}). $$
Moreover, every point in $\sigma_{k,\Real}^0(\Veronese{n-1}{d})$ can be obtained like that.
Hence, we conclude that the projective neuromanifold of the shallow monomial MLP with layer widths $(n,k,1)$ and activation degree $d$ equals
\begin{equation}
    \Mcal = \sigma_{k,\Real}^0(\Veronese{n-1}{d}). \label{eq:nmfVer}
\end{equation}
Subnetworks correspond to lower secants of the Veronese variety: since neurons with vanishing outgoing weights do not contribute to $\varphi(\mathbf W)$ and proportional ones repeat a point $p_i$, the map $\varphi$ sends the subnetworks onto $\sigma_{k-1,\Real}^0(\Veronese{n-1}{d})$.

\subsection{Symmetric Tensors and their (Border) Rank}
The definitions of real and complex rank (over any variety) are well studied notions
\cite{Comon2020TopologyTensorRanks, BuczynskiLandsberg2014}.
For us, ranks of symmetric tensors are relevant.
Fix an integer $d\geq 2$, a field $\mathbb{K} \in \{\Real, \mathbb{C}\}$, and a $\mathbb{K}$-vector space $V$ of dimension $n$. 
\begin{definition}
    The \emph{Waring rank} or \emph{symmetric rank} of $p\in \Proj(\Sym^d(V))$ is 
\begin{equation*}
    \rk_\mathbb{K}(p)=\min\{k\mid p\in \sigma_{k,\mathbb{K}}^0(\Veronese{n-1}{d})\},
\end{equation*}
i.e., the smallest number $k$ such that $p$ is on a secant through $k$ points of $\Veronese{n-1}{d}$. 
\end{definition}
As we only consider symmetric tensors in this article, we will often omit the terms ``symmetric'' or ``Waring'', and simply call $\rk_\mathbb{K}(p)$ the  rank of  $p$.
Algebraically, that rank is the smallest $k$ such that there are $f_1,\dots,f_k\in V$ and $a_1,\dots,a_k\in \mathbb{K}$ with $p=[a_1f_1^d+\dots+a_kf_k^d]$.

It is a classical observation that the sets $\{p\in\Proj(\Sym^d(V))\mid \rk_\mathbb{K}(p)\leq k\}$ are generally not (Euclidean nor Zariski) closed. Hence, we define: 
\begin{definition}
    The \emph{(Waring / symmetric) border rank} of $p\in \Proj(\Sym^d(V))$ is 
\begin{equation*}
    \brk_\mathbb{K}(p)=\min\big\{k\mid p\in\EuclClosure{\sigma_{k,\mathbb{K}}^0(\Veronese{n-1}{d})}\big\}.
\end{equation*}
\end{definition}

\noindent
Observe that classically the definition of complex border rank uses $$\sigma_{k,\mathbb{C}}(\Veronese{n-1}{d})=\ZarClosure{\sigma_{k,\mathbb{C}}^0(\Veronese{n-1}{d})},$$ but that over $\mathbb{C}$, the Zariski and Euclidean closures of constructible sets agree.

\begin{remark}
\label{rem: Distinctness of real and cmplx bd rk}
    In general, all four notions of rank (border or not, $\Real$ vs. $\mathbb{C}$) are distinct.
    In some trivial cases they can coincide. For instance, for $\mathbb{K}\in\{\Real,\mathbb{C}\}$ and a symmetric tensor with $\rk_\mathbb{K}(p)\leq2$, we have $ \rk_\mathbb{K}(p)=\brk_\mathbb{K}(p)$. Also,
    every real tensor $p\in\Proj(\Sym^d(V))_\Real$ satisfies $\rk_\Real(p)=1$ if and only if  $\rk_\mathbb{C}(p)=1$.  
\end{remark}

We can interpret \eqref{eq:nmfVer} in the language of tensors: The projective neuromanifold of the shallow monomial MLP with layer widths $(n,k,1)$ and activation degree $d$ equals
\begin{equation*}
    \Mcal = \{p\in\Proj(\Sym^d(\Real^n)) : \rk_\Real(p)\leq k\}.
\end{equation*}
From this description we see immediately that the neuromanifold is in general not Euclidean closed. 
In fact, its Euclidean closure is
\begin{align*}
    \EuclClosure{\Mcal} = \{p\in\Proj(\Sym^d(\Real^n)) : \brk_\Real(p)\leq k\}.
\end{align*}

\section{Problem Setup and Motivation} \label{sec:setup}

We now return to our machine learning perspective that motivates this work. 
A classical way to train a neural network is by minimizing a mean-squared error (MSE) loss over its weights. 
That optimization problem is equivalent to solving a (potentially degenerate) Euclidean distance minimization problem over the neuromanifold. 
More formally, we consider a neuromanifold $\hat\Mcal \subset \Real^{M}$ as in Definition \ref{def:nmf}, where $\mathbb{R}^{M}$ is the coefficient space of polynomial functions $\mathbb{R}^{n_0}\to \Real^{n_L}$ of bounded degree.  
Given a finite dataset  $\mathcal D\subset \Real^{n_0}\times\Real^{n_L}$, the mean-squared error loss of a polynomial function $f: \Real^{n_0}\to \Real^{n_L}$ is 
$$
    \mathrm{MSE}_{\mathcal{D}} (f)= \frac{1}{|\mathcal{ D|}} \sum_{(x,y)\in\mathcal D} \Vert y-f(x)\Vert^2.
    $$
Identifying $f$ with its coefficient vector in $\Real^{M}$,
the following proposition expresses MSE minimization in terms of a Euclidean (semi-)norm on $\Real^{M}$ that is given by a symmetric, positive semidefinite matrix $Q \in \Real^{M \times M}$: 
$\Vert v \Vert_Q := \sqrt{v^\top Q v}$. 

\begin{proposition}[{\cite[Proposition 2.6]{marchetti2025critical}}]
\label{prop: MinimizerProp}
     There is a polynomial function $u\in\Real^{M}$ and a symmetric, positive semidefinite matrix $Q \in \Real^{M \times M}$, both depending on $\mathcal D$, such that for any set of polynomial functions $\hat \Mcal\subset\Real^{M}$, we have the equality
    \begin{equation*}
        \underset{f\in\hat\Mcal}{\operatorname{argmin}}\ \mathrm{MSE}_\mathcal D(f)=
        \underset{f\in\hat\Mcal}{\operatorname{argmin}} \,  \Vert f-u\Vert_Q^2.
    \end{equation*}
\end{proposition}

In fact, \cite{marchetti2025critical} provides an (explicit) constant $C\in\Real$, such that there is an equality of functions $\Real^{M}\to\Real$:
\begin{equation*}
    |\mathcal D|\ \mathrm{MSE}_\mathcal D = \left(f\mapsto \Vert f-u\Vert_Q^2-C\right).
\end{equation*}
Thus, also when the minimizer is not uniquely defined (since $\Vert\cdot\Vert_Q$ can also vanish on nonzero functions), the equality in Proposition \ref{prop: MinimizerProp} holds as an equality of sets of all minimizers.
Further, \cite{marchetti2025critical}  explains that when the dataset $\mathcal{D}$ is sufficiently large and  generic, then the matrix $Q$ is positive definite and $\Vert \cdot \Vert_Q$ is a nondegenerate Euclidean norm on $\mathbb{R}^{M}$.
Moreover, $u$ can be assumed to be a generic point in $\Real^{M}$, independently of $Q$ \cite[Prop. 2.9]{marchetti2025critical}.

\addvspace{0.7\baselineskip}
Since optimizers to MSE loss are solutions to closest point problems, ``extremal'' points can more likely arise as solutions, as we illustrate in Example \ref{ex:boundary of semi-alg sets}.
These extremal points can be either singular or boundary points. 
To capture the extremal boundary points of a sub-dimensional semi-algebraic set correctly, we use its  boundary relative to its Zariski closure:

\begin{definition}
    Let $X\subset\mathbb R^M$ be a semi-algebraic set. Equip its Zariski closure $\ZarClosure{X}$  inside $\mathbb{R}^M$ with the subspace topology induced by the Euclidean topology on $\Real^M$.
    The \emph{relative boundary} of $X$, denoted by $\partial X$,
    is the boundary of $X$ under the Euclidean subspace topology on~$\ZarClosure{X}$.
\end{definition}

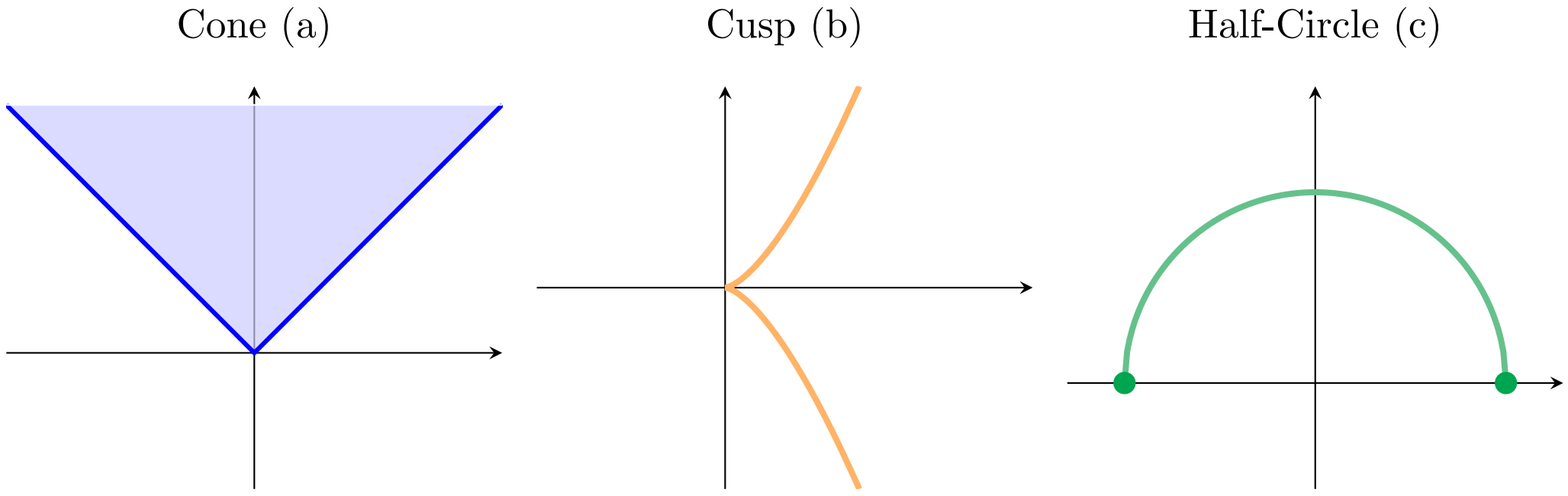
\begin{figure}[htb]
\centering
    \begin{tikzpicture}
    \begin{groupplot}[group style = {group size = 3 by 1, horizontal sep = 0.3cm},
    width = \textwidth*0.4, 
    axis lines = middle,
    ticks=none, axis equal,
    every axis line/.style = {line width=2pt}
    ]
    
        \nextgroupplot[ymax = 4.3, title={Cone (a)}]
        \addplot[name path = absShape, domain = -4:4, samples = 11, blue,
            line width = \lineStrengthPic*0.75] {abs(x)};
        \addplot[name path = upper, domain = -4:4, samples = 10, blue!0]{4};
        \addplot[blue!20, opacity = 0.7] fill between[of=upper and absShape,
            soft clip={domain=-4:4}];
    
        \nextgroupplot[xmin = -2, xmax = 4, title={Cusp (b)}]
        \addplot[domain=-1.5:1.5, samples=30, smooth, orange!60,
        line width=\lineStrengthPic]({x^2},{x^3});
    
        \nextgroupplot[xmin = -1.3, xmax=1.3, ymax = 1.3, ymin = -0.3,
        title = {Half-Circle (c)}]
        \addplot[domain=-1:1, samples=150, Green!60, line width=\lineStrengthPic] {sqrt(1-x^2)};
        \addplot[Green,line width = 1*\lineStrengthPic, mark = *] coordinates{
        (1,0)
        };
        \addplot[Green, line width = 1*\lineStrengthPic, mark = *] coordinates{(-1,0)};
        
    \end{groupplot}
    \end{tikzpicture}
    \caption{The semi-algebraic sets from Example \ref{ex:boundary of semi-alg sets}.}
\end{figure}

\begin{example}
\label{ex:boundary of semi-alg sets}
    \begin{enumerate}
        \item[(a)] Consider
        $X =\{(x,y)\in\mathbb R^2: x\leq y, \,  -x\leq y\}
        =\{|x|\leq y\}$.
        This is a full-dimensional semi-algebraic set
        and its relative boundary coincides with its usual Euclidean boundary:
        $\partial X=\{|x|=y\}$. For every $u \in \Real^2 \setminus X$, the closest point in $X$ under any distance will lie on $\partial X$.
        Hence, distance minimization between points and $X$ is implicitly biased to the boundary $\partial X$.
        \item[(b)] The set $X= \{(x,y): y^2-x^3=0\}$ 
        is Zariski closed.
        Therefore, 
        its relative boundary is empty. 
        Still, Euclidean distance minimization between points and $X$ is implicitly biased to the singular point $( 0,0 )$, in the sense that the set of $u \in \mathbb{R}^2$ that are closer to the cusp than to any other point on $X$ is full-dimensional
         \cite{brandt2019voronoi}.
         Thus, for any probability distribution on $\Real^2$ with full support, the probability that the cusp is a global minimizer is positive, while that probability is zero for any fixed smooth point on $X$.
        \item[(c)] $X=\{(x,y): x^2+y^2=1, \, y\geq 0\} $
        is a one-dimensional semi-algebraic set. Its Zariski closure
        $\ZarClosure{X} = \{x^2+y^2=1\}$ is the circle.
        The usual Euclidean boundary of $X$ (in the Euclidean topology on $\Real^2$) is all of $X$.
        The relative boundary consists precisely of the two ``end points'': 
        $\partial X = \{(\pm1,0)\}$.
        For every $u \in \Real^2$ in the lower half-plane, one of these two points will be a global optimum when minimizing the standard Euclidean distance from $u$ to $X$. 
        Hence, this minimization problem is implicitly biased to the relative boundary $\partial X$. There is no implicit bias to any finite subset of $X \setminus \partial X$.
    \end{enumerate}
\end{example}

Based on these toy examples, one may want to ask the following questions for any polynomial neural network architecture:
Which points on its neuromanifold are singular? 
What is the relative boundary of the neuromanifold? 
Which boundary points lie on the neuromanifold and how can we interpret them as networks?
Which boundary points lie outside of the neuromanifold (and thus cause parameter explosion during training)?
We answer these questions for shallow, single-output, monomial MLPs with a sufficiently large activation degree  in Sections \ref{sec:sing} and~\ref{sec:boundary}.

\subsection{A Case Study on Implicit Bias}
\label{sec:voronoi}

Once a classification of singular and boundary points for a given neuromanifold has been obtained, one may further ask to which of these loci Euclidean distance minimization between points and the neuromanifold is implicitly biased.
We propose here a systematic framework based on Voronoi cells in order to investigate such implicit bias. 
We then explore this framework through the example of the monomial MLP with layer widths $(2,2,1)$.
The systematic study of implicit bias in the wider shallow monomial MLPs, whose boundary and singularities we describe in Sections \ref{sec:sing} and~\ref{sec:boundary}, is left for future work.

We begin with explaining our framework. 
Following the setting of Section \ref{sec:setup}, we fix a  symmetric positive definite matrix  $Q \in \Real^{M \times M}$ such that $\Vert \cdot \Vert_Q$ is a nondegenerate Euclidean norm on $\Real^M$.
To measure whether a certain  subset of the neuromanifold is more exposed under loss minimization than other comparable subsets, we analyze the following objects:

\begin{definition}  \label{def:exposedFunctionSpace}
Let $X \subseteq \mathbb{R}^M$ be a semi-algebraic subset, and let  $f \in X$.
    \begin{enumerate}
        \item The \emph{Voronoi cell} of $X$ at $f$ w.r.t. $Q$ is 
        $\mathrm{Vor}_{X,Q}(f) := \{ u \in \mathbb{R}^M : f \in \underset{g\in X}{\operatorname{argmin}} \Vert g-u \Vert_Q^2 \}.$
        \item The \emph{local Voronoi cell} of $X$ at $f$ w.r.t. $Q$ is 
        $$\mathrm{Vor}_{X,Q}^\mathrm{loc}(f) := \{ u \in \mathbb{R}^M : f \text{ is a local minimizer of } X \ni  g\mapsto  \Vert g-u \Vert_Q^2 \}.$$
        \item The \emph{affine normal cone} of $X$ at $f$ w.r.t. $Q$ is  $f + \mathcal{N}_{X,Q}(f)$, where $$\mathcal{N}_{X,Q}(f) := \{ u \in \mathbb{R}^M : \limsup_{ g \in X, g \neq f, g \to f} \frac{\langle u, g-f \rangle_Q}{\Vert g-f \Vert_Q} \leq 0  \}.$$
    \end{enumerate}
     We call a subset $\mathcal{S} \subseteq X$ \emph{globally / locally / critically exposed} if \begin{align*}
        \bigcup_{f \in \mathcal{S}} \mathrm{Vor}_{X,Q}(f) \quad \text{ or } \quad \bigcup_{f \in \mathcal{S}} \mathrm{Vor}^\mathrm{loc}_{X,Q}(f) \quad \text{ or } \quad \bigcup_{f \in \mathcal{S}} \left(f + \mathcal{N}_{X,Q}(f) \right),
    \end{align*}
    respectively, is full-dimensional.
\end{definition}

\noindent
If a subset $\mathcal{S} \subseteq X$ is globally / locally / critically exposed, then every probability distribution on $\Real^M$ with full support satisfies that a point in $\mathcal{S}$ is a global minimizer / local minimizer / critical point of $X \ni g \mapsto  \Vert g-u \Vert_Q^2$ with positive probability in $u$.
Otherwise, a global / local minimizer / critical point lies on $\mathcal{S}$ with probability zero.

We  define the analog notions in parameter space:

\begin{definition} \label{def:exposedParamSpace}
Let $\hat\varphi: \Real^P \to \Real^M$ be an algebraic map, and let $\mathbf{W} \in \Real^P$.
    \begin{enumerate}
        \item The \emph{Voronoi cell} of $\hat\varphi$ at $\mathbf{W}$ w.r.t. $Q$ is 
        $$\mathrm{Vor}_{\hat\varphi,Q}(\mathbf{W}) := \{ u \in \mathbb{R}^M : \mathbf{W} \in \underset{\mathbf{V}\in \Real^P}{\operatorname{argmin}} \Vert \hat\varphi(\mathbf{V}) -u \Vert_Q^2 \}.$$
        \item The \emph{local Voronoi cell} of $\hat\varphi$ at $\mathbf{W}$ w.r.t. $Q$ is 
        $$\mathrm{Vor}_{\hat\varphi,Q}^\mathrm{loc}(\mathbf{W}) := \{ u \in \mathbb{R}^M : \mathbf{W} \text{ is a local minimizer of } \Real^P \ni  \mathbf{V}\mapsto  \Vert \hat\varphi(\mathbf{V})-u \Vert_Q^2 \}.$$
        \item The \emph{affine normal space} of $\hat\varphi$ at $\mathbf{W}$ w.r.t. $Q$ is  $\hat\varphi(\mathbf{W}) + \mathcal{N}_{\hat\varphi,Q}(\mathbf{W})$, where $\mathcal{N}_{\hat\varphi,Q}(\mathbf{W}) := (\mathrm{im}\, D_\mathbf{W} \hat\varphi)^{\perp_Q}$.
    \end{enumerate}
    We say that $\Theta \subseteq \Real^P$ is \emph{globally / locally / critically exposed} if
\begin{align*}
        \bigcup_{\mathbf{W} \in \Theta} \mathrm{Vor}_{\hat\varphi,Q}(\mathbf{W}) \quad \text{ or } \quad \bigcup_{\mathbf{W} \in \Theta} \mathrm{Vor}^\mathrm{loc}_{\hat\varphi,Q}(\mathbf{W}) \quad \text{ or } \quad \bigcup_{\mathbf{W} \in \Theta} \left(\hat\varphi(\mathbf{W}) + \mathcal{N}_{\hat\varphi,Q}(\mathbf{W}) \right),
    \end{align*}
    respectively, is full-dimensional.
\end{definition}

\begin{remark} \label{rem:exposednessRelations}
Let $\hat\varphi: \Real^P \to \Real^M$ be an algebraic map, $\hat \Mcal = \mathrm{im}(\hat \varphi)$,  $\mathbf{W} \in \Real^P$, and $f = \varphi(\mathbf{W})$. Then: 
    \begin{align*}
        \begin{array}{ccc}
            \mathrm{Vor}_{\hat\varphi,Q}(\mathbf{W}) & = &  \mathrm{Vor}_{\hat\Mcal,Q}(f) \\
            \rotatebox[origin=c]{-90}{$\subseteq$} && \rotatebox[origin=c]{-90}{$\subseteq$}\\
            \mathrm{Vor}^\mathrm{loc}_{\hat\varphi,Q}(\mathbf{W}) & \supseteq &  \mathrm{Vor}^\mathrm{loc}_{\hat\Mcal,Q}(f) \\
             \rotatebox[origin=c]{-90}{$\subseteq$} && \rotatebox[origin=c]{-90}{$\subseteq$}\\
             f+\mathcal{N}_{\hat\varphi,Q}(\mathbf{W}) & \supseteq & f+\mathcal{N}_{\hat\Mcal,Q}(f)
        \end{array}
    \end{align*}
    In particular, global exposedness implies local exposedness, which in turn implies critical exposedness. Furthermore, if a subset $\mathcal{S} \subseteq \hat\Mcal$ is \emph{globally / locally / critically exposed},  so is $\hat\varphi^{-1}(\mathcal{S})$.
\end{remark}

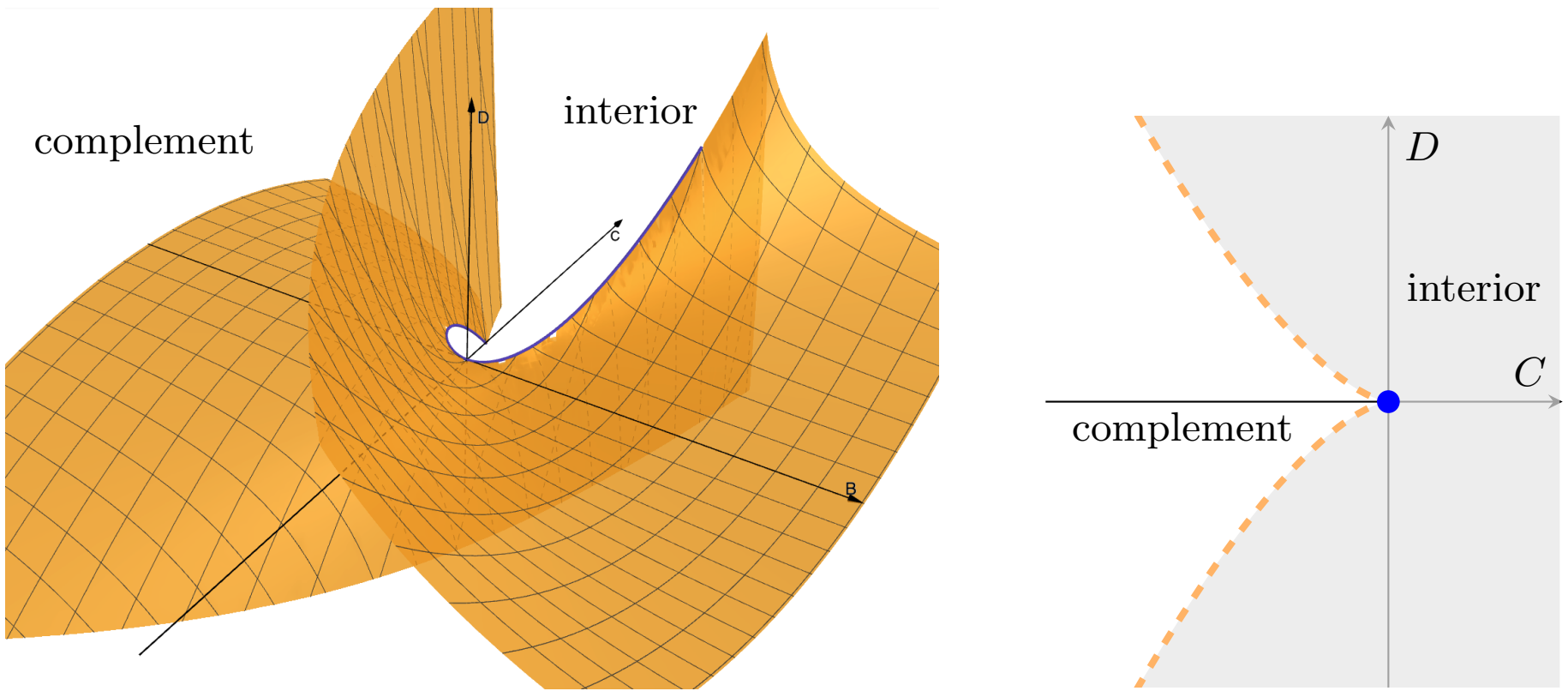
\begin{figure}[htb]
    \centering
    \begin{tikzpicture}
        \node[inner sep=0] (img) {\includegraphics[width=.49\linewidth]{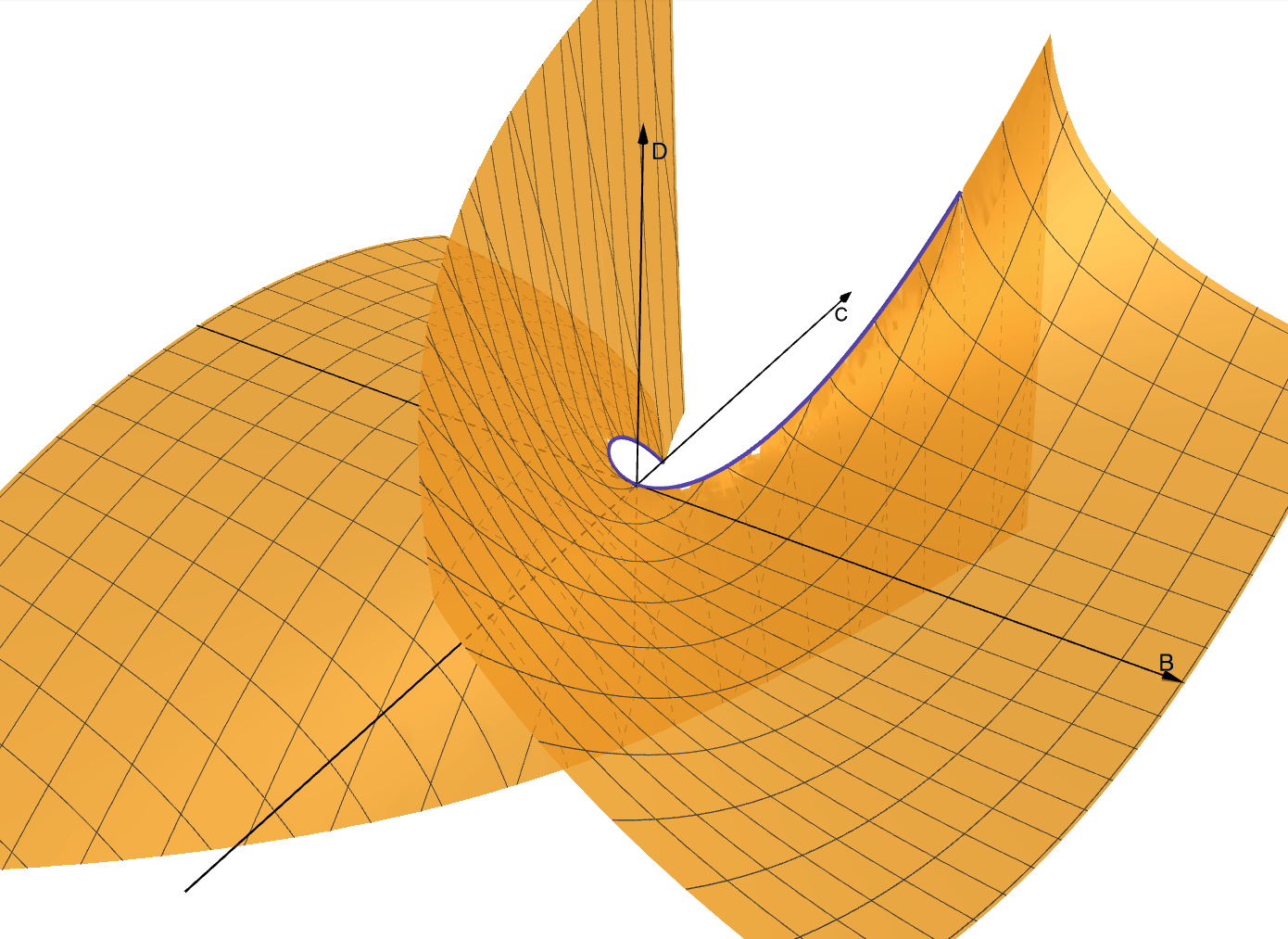}};
        \begin{scope}[
        shift = {(img.south west)}, x = {(img.south east)},
        y = {(img.north west)}]
            \node[draw=none] at (0.67,0.85) {\small interior};
            \node[draw=none] at (0.15,0.8) {\small complement};
        \end{scope}
    \end{tikzpicture}
    ~~~~~~\begin{tikzpicture}
    \begin{axis}[width=0.47\textwidth,
    height=0.3\textwidth,
    scale only axis,
    axis lines = middle,
    ticks=none, 
    axis equal image,
    every axis line/.style = {line width=2pt},
    xmin=-12, xmax=6.1, ymin=-10, ymax=10,
    xlabel={$C$}, xlabel style={font=\small},
    ylabel={$D$}, ylabel style={font=\small},
    ]
        \addplot[name path = cusp, domain=-2:2, samples=30, smooth, orange!60, dashed,
        line width=\lineStrengthPic]({-3*x^2},{2*x^3});
        \addplot[name path = rightBorder, draw=none] coordinates {(6,-10) (6,10)};
        \addplot[gray!20, opacity = 0.7] fill between [of=rightBorder and cusp,
            soft clip={domain=-11:6.1}];
        \node[draw=none] at (3,4) {\small interior};
        \node[draw=none] at (-7.2,-1) {\small complement};
        \addplot[blue, line width = 1pt, mark = *] coordinates{(0,0)};
    \end{axis}
    \end{tikzpicture}
    \caption{Left: Neuromanifold $\Mcal$ of the MLP with layer widths $(2,2,1)$ and activation $\sigma(z)=z^3$ from Example \ref{ex:RNC} in the affine chart $\{ A=1 \}$; the yellow surface is the boundary $\partial M$, which is the zero locus of the discriminant of cubic polynomials $x^3 + B x^2y + C xy^2+ Dy^3$; the blue curve is the boundary part that is parametrizable, i.e.  $\mathcal{M} \cap \partial \Mcal$, which equals the twisted cubic; the interior of $M$ consists of cubic polynomials with negative discriminant. 
    \\Right: Intersection with normal plane of the twisted cubic curve $\mathcal{M} \cap \partial \Mcal$ at origin.
    }
    \label{fig:nmf}
\end{figure}

The notions from Definition \ref{def:exposedFunctionSpace} have  already been studied in \cite{ribot2026neural} (using different nomenclature), but that article neglected the parametrized perspective from Definition \ref{def:exposedParamSpace}, which is crucial for deep learning, as network training takes place in parameter space. We illustrate the difference in the following case study:

\begin{example} \label{ex:RNC}
    Consider the MLP with layer widths (2,2,1) and activation $\sigma(z)=z^d$ for $d \geq 3$. 
    Theorem \ref{thm: General Veronese lines}  describes the relative boundary of its projective neuromanifold $\mathcal{M} \subset \mathbb{P} (\Real[x,y]_d) \cong \mathbb{P}^d$. 
    The Veronese variety that appears in that theorem is the rational normal curve $C \subseteq \mathbb{P}^d$ of degree $d$. Its tangential surface is the \emph{coincident root locus} $\Delta_{(d-1,1)}$ consisting of polynomials in $\mathbb{P} (\Real[x,y]_d)$ with a root of multiplicity at least $d-1$. 
    If $d=3$, then  $\Delta_{(d-1,1)}$ is the classical discriminant surface
    $Z(\delta) \subseteq \mathbb{P}^3$, where $\delta :=  B^2C^2-4AC^3-4B^3D-27 A^2D^2+18 ABCD$, consisting of polynomials $[f] = [Ax^3 + Bx^2y + Cxy^2 + Dy^3]$ with a repeated root. 
    Theorem \ref{thm: General Veronese lines} tells us that 
    \begin{align*}
        \partial\Mcal = \Delta_{(d-1,1)} \quad \text{ and } \quad \Mcal \cap \partial\Mcal = C. 
    \end{align*} 
    The relative interior of $\Mcal$ is 
    \begin{align} \label{eq:nmfInt}
        \Mcal \setminus \partial \Mcal = \{ [b_1 \ell_1^d + b_2 \ell_2^d]  : b_1,b_2 \in \Real \setminus \{ 0 \} \text{ and } \ell_1, \ell_2 \in \Real[x,y]_1 \text{ are linearly independent} \}. 
    \end{align}
    If $d = 3$, that locus consists precisely of the polynomials with negative discriminant: 
    \begin{align} \label{eq:nmfTCC}
     \text{If } d=3, \text{ then }   \Mcal \setminus \partial \Mcal = \{ [f] : \delta(f) < 0 \}.
    \end{align}
    This can be seen as follows:
    First, any $[f] \in \mathcal{M}$ can be written as $f = \ell_1^3 + \ell_2^3$ for some linear forms $\ell_1, \ell_2$. If the linear forms are linearly dependent, then $[f] \in C$. Otherwise, there is an invertible change of coordinates $T \in \mathrm{GL}_2(\Real)$ mapping $(x,y)^\top$ to $(\ell_1,\ell_2)^\top$, and so $\delta(f) = (\det T)^6 \delta(x^3+y^3) = -27 (\det T)^6 <0$.
    Second, for the converse inclusion, we show that every polynomial $[f]$ with negative discriminant is in $\mathcal{M}$. Every such $f$ can be written as $f = \ell q$, where $\ell$ is a real linear form and $q$ a definite quadratic form. Pick signs so that $q$ is positive definite. 
    Completing the square, we can write $q = a \ell^2 + b \ell'^2$ for some $a,b >0$ and some real linear form $\ell'$. We then conclude that $f = a \ell^3 + b \ell \ell'^2 = \frac{a}{2} \left( (\ell+\lambda \ell')^3 + (\ell-\lambda \ell')^3 \right)$ with $\lambda = \sqrt{\frac{b}{3a}}$ lies in $\Mcal$.

    Hence, the affine neuromanifold $\hat \Mcal$ is a semi-algebraic subset of $\Real^{d+1}$ that is neither Euclidean open nor Euclidean closed.
    Let us denote its Euclidean closure by $X$, that is, $X = \hat \Mcal  \cup \hat \Delta_{(d-1,1)}$.
    In the case $d=3$, $\hat \Mcal$ is a full-dimensional subset of $\Real^4$, which is depicted in Figure \ref{fig:nmf}; its Euclidean closure is  $X = \{ f \in \mathbb{R}^4 : \delta(f) \leq 0 \}$.
    
    For any $d \geq 3$, it has been shown in \cite{ribot2026neural} that
    \begin{align} \label{eq:RNCnotExposed}
        \bigcup_{f \in \hat C} \mathrm{Vor}_{X,Q}(f) =  \bigcup_{f \in \hat C} \mathrm{Vor}^\mathrm{loc}_{X,Q}(f) =  \bigcup_{f \in \hat C} \left(f + \mathcal{N}_{X,Q}(f) \right) = \hat C,
    \end{align}
    which means that the affine cone $\hat C$ over the rational normal curve is not exposed in function space (neither globally, locally, nor critically). 
    In other words, the relative boundary points of the neuromanifold that the MLP can parametrize (i.e., the subnetworks) are not exposed in function space.
    
    However, we can see that $\bigcup_{f \in \hat \Delta_{(d-1,1)} \setminus \hat C} \mathrm{Vor}_{X,Q}(f)$ is full-dimensional, and so the relative boundary points of the neuromanifold that cannot be parametrized by the MLP are globally exposed in function space.
    This union of Voronoi cells is full-dimensional as it contains a small tubular neighborhood around $\hat\Delta_{(d-1,1)} \setminus \hat C$ on the outward side of $X$.
    This is true since any $f\in \hat \Delta_{(d-1,1)} \setminus \hat C$ is a smooth point of both $\hat \Delta_{(d-1,1)}$ and (the Zariski closure of) $X$, and thus we get for sufficiently small $\nu_1 \in (T_f X)^{\perp_Q}$ and a sufficiently small outward $Q$-conormal $\nu_2$ to $\hat \Delta_{(d-1,1)}$ within $X$ that $f + \nu_1+\nu_2$ has $f$ as its nearest point in $X$.
    In the case $d=3$, we can be more explicit, since
    \eqref{eq:RNCnotExposed} implies that
    \begin{align*}
         \bigcup_{f \in \hat \Delta_{(2,1)} \setminus \hat C} \mathrm{Vor}_{X,Q}(f)  = \{ u \in \Real^4 : \delta(u)>0 \} \cup \hat \Delta_{(2,1)} \setminus \hat C \quad \text{ for } d=3;
    \end{align*}
     in particular, for all $u$ with positive discriminant, converging to an infimum of $\Vert \varphi(\mathbf{W})-u \Vert_Q$ is only possible if some of the entries of $\mathbf{W}$ diverge. 

    In parameter space, where network training is typically performed, exposedness of the rational normal curve on the relative boundary of $\mathcal{M}$ behaves differently:
    Writing  $\mathbf{W} = (\left[ b_1 \, b_2 \right], W_1)$, observe that $\varphi^{-1}(C) = Z(\det W_1) \cup Z(b_1) \cup Z(b_2)$. The first component corresponds to the two hidden neurons being proportional, while in the latter two components outgoing weights vanish. 
    Each of these three components parametrizes $C$. 
    It follows from Remark \ref{rem:exposednessRelations} and \eqref{eq:RNCnotExposed} that
    \begin{align*}
        \bigcup_{\mathbf{W} \in  Z(\det W_1)} \mathrm{Vor}_{\hat\varphi,Q}(\mathbf{W}) = \bigcup_{\mathbf{W} \in  Z(b_1)} \mathrm{Vor}_{\hat\varphi,Q}(\mathbf{W})
        = \bigcup_{\mathbf{W} \in  Z(b_2)} \mathrm{Vor}_{\hat\varphi,Q}(\mathbf{W})  = \hat C,
    \end{align*}
    meaning that none of these three components is globally exposed in parameter space.
    However, it has been shown in \cite[Theorem 4.3]{shahverdi2026learning} that 
    each of the three components $Z(\det W_1) \cup Z(b_1) \cup Z(b_2)$ is critically exposed.
    We prove below that the components $Z(b_1)$ and $Z(b_2)$ are not locally exposed, while the proportional-neuron component $Z(\det W_1)$ is indeed locally exposed in parameter space. 
    Hence, the bias of this MLP to subnetworks caused by proportional neurons can indeed be explained by studying static geometry, although \cite{ribot2026neural} claimed the opposite. 
    We summarize the exposedness behavior of the different components in Table \ref{tab:RNCexposed}.

    \begin{table}[htb]
    \centering
    \begin{tabular}{c||c|c||c}
    & proportional neurons & vanishing outgoing weights & $\partial \Mcal \cap \Mcal$ \\ \hline
    globally exposed & no \cite{ribot2026neural} & no \cite{ribot2026neural} & no \cite{ribot2026neural} \\
     locally exposed & yes (Lemma \ref{lem:RNCredundant})& no (Lemma \ref{lem:RNCdead}) & no \cite{ribot2026neural} \\
     critically exposed & yes \cite{shahverdi2026learning} & yes \cite{shahverdi2026learning} & no \cite{ribot2026neural} \\
    \end{tabular}
    \caption{MLP with layer widths $(2,2,1)$ and activation $\sigma(z)=z^d$, $d\geq 3$, from Example \ref{ex:RNC}: Exposedness of $\partial \Mcal \cap \Mcal$ in function space and of the parameter sets mapping there.}
    \label{tab:RNCexposed}
\end{table}
    
    The difference in the local exposedness of the components corresponding to proportional neurons and neurons with vanishing outgoing weights can be observed in practice. To illustrate this, we implemented the following experiment in the case $d=3$. We sampled $u \in \mathbb{R}^4$ from a Gaussian distribution, and trained an MLP as above on the objective $\mathbf{W} \mapsto \Vert \hat\varphi(\mathbf{W}) -u \Vert^2$ via gradient descent with adaptive step size, to facilitate convergence, and with randomly initialized $\mathbf{W} \in \mathbb{R}^6$, from a Gaussian distribution. We then considered whether a run converged, and in the affirmative case, whether it ended up (up to a tolerance) in a subnetwork. Out of $1000$ samples of $u$, $194$ runs converged to a subnetwork with proportional neurons (i.e., with  $\det W_1 =0$), $404$ converged to non-subnetwork weights, $392$ diverged, and $10$ converged to a subnetwork with a vanishing weight in $W_2$. 
    All 194 proportional-neuron subnetworks are local minima, while the 10 subnetworks arising from vanishing outgoing weights are saddles. 
    The PyTorch code for the experiment, together with additional results, can be found at the following link: \url{https://drive.google.com/drive/folders/15TpQTO3XLCfqWsOKIB3c9gfJ6pqWMzmZ?usp=sharing}. 
\end{example}

\begin{lemma} \label{lem:RNCdead}
    The components in Example \ref{ex:RNC} where one of the entries of $W_2$ vanishes are not locally exposed in parameter space.
\end{lemma}
\begin{proof}
    We  prove for every $\mathbf{W} \in  Z(b_2)$ that
    \begin{align*}
    \mathrm{Vor}^\mathrm{loc}_{\hat\varphi,Q}(\mathbf{W})  = \{ \hat\varphi(\mathbf{W}) \}.
    \end{align*}
    To see this, write 
    $\mathbf{W} = ([b_1 \, 0], W_1)$ and let $\ell_1,\ell_2 \in \Real[x,y]_1$ be the linear forms whose coefficients are given by the first and second row of $W_1$, respectivly. Then, 
    $\hat\varphi(\mathbf{W}) = b_1 \ell_1^d$. Further, let $u \in \mathrm{Vor}^\mathrm{loc}_{\hat\varphi,Q}(\mathbf{W})$.
    For any $\varepsilon \in \Real \setminus \{ 0 \} $ with sufficiently small absolute value and any linear form $\ell'$ sufficiently close to $\ell_2$,  we have that
    \begin{align*}
        \Vert \hat\varphi(\mathbf{W}) - u \Vert_Q^2 \leq \Vert \hat\varphi(\mathbf{W}) + \varepsilon \ell'^d - u \Vert_Q^2. 
    \end{align*}
    Hence, $0 \leq \Vert \hat\varphi(\mathbf{W}) + \varepsilon \ell'^d - u \Vert_Q^2 - \Vert \hat\varphi(\mathbf{W}) - u \Vert_Q^2 = \varepsilon^2 \Vert  \ell'^d \Vert_Q^2 + 2 \varepsilon \langle \hat\varphi(\mathbf{W}) - u , \ell'^d \rangle_Q$, which implies
    $2 |\langle \hat\varphi(\mathbf{W}) - u , \ell'^d \rangle_Q| \leq |\varepsilon| \, \Vert  \ell'^d \Vert_Q^2 \overset{\epsilon \to 0}{\longrightarrow} 0$.
    Since the powers $\ell'^d$ of linear forms in a Euclidean neighborhood around $\ell_2$ span all of $\Real[x,y]_d$ and $Q$ is positive definite, we conclude  that $\hat\varphi(\mathbf{W}) - u=0$. 
\end{proof}

\begin{lemma} \label{lem:RNCredundant}
    The proportional-neuron component $Z(\det(W_1))$ in Example \ref{ex:RNC} is locally exposed in parameter space.
\end{lemma}
\begin{proof}
    We denote the standard basis vector in $\Real^{d+1}$ corresponding to the monomial $x^{d-j}y^j \in \Real[x,y]_d$ by $e_j \in \Real^{d+1}$.
    We consider the target $u_0 := e_0 - Q^{-1} e_2$, , and 
    will first prove that $(\left[ \begin{smallmatrix}
        \frac{1}{2} & \frac{1}{2}
    \end{smallmatrix} \right], \left[ \begin{smallmatrix}
        1 & 0 \\  1&0
    \end{smallmatrix} \right]) \in Z(\det W_1)$ is a local minimizer of $ \mathbf{W} \mapsto  \Vert \hat\varphi(\mathbf{W})-u_0 \Vert_Q^2 $.
    This means to show that $\theta := (\frac{1}{2},\frac{1}{2},0,0)$ is a local minimum of $(b_1,b_2,a_1,a_2) \mapsto \Vert \hat\varphi(\left[ \begin{smallmatrix}
        b_1 & b_2
    \end{smallmatrix} \right], \left[ \begin{smallmatrix}
        1 & a_1 \\  1&a_2
    \end{smallmatrix} \right])-u_0 \Vert_Q^2$.
    For that, we write $\psi(a) := \sum_{j=0}^d \binom{d}{j} a^je_j$ for the coefficient vector of $(x+ay)^d$ and set $F(b_1,b_2,a_1,a_2) := \hat\varphi(\left[ \begin{smallmatrix}
        b_1 & b_2
    \end{smallmatrix} \right], \left[ \begin{smallmatrix}
        1 & a_1 \\  1&a_2
    \end{smallmatrix} \right]) = b_1 \psi(a_1) + b_2 \psi(a_2)$.
    We then compute
    \begin{align}
        \label{eq:gradientRNC}
        \nabla \Vert F - u_0 \Vert_Q^2 =  2\, J_F^\top \,  Q\, (F-u_0), \text{ where } J_F = \left[ \begin{array}{cccc}
       \psi(a_1) & \psi(a_2) 
       &
       b_1 \psi'(a_1) & b_2\psi'(a_2)
    \end{array} \right].
    \end{align}
    Since $F(\theta) = e_0$, we obtain that $Q(F(\theta)-u_0) = e_2 $, and so the gradient \eqref{eq:gradientRNC}  at $\theta$ equals $\left(2[\psi(0)]_2, 2[\psi(0)]_2,  [\psi'(0)]_2, [\psi'(0)]_2\right)^\top = (0,0,0,0)^\top$.
    Next, we compute the Hessian
    \begin{align}
        \label{eq:RNChessian}
       H :=   \nabla^2 \Vert F - u_0 \Vert_Q^2 = 2 J_F^\top Q J_F + 2 \sum_{j=0}^d [Q(F-u_0)]_j \cdot \nabla^2 F_j.
    \end{align}
    Since $F_2 = \binom{d}{2}(a_1^2b_1+a_2^2b_2)$, we have that $\nabla^2 F_2 (\theta) = \mathrm{diag}(0,0,\binom{d}{2},\binom{d}{2})$, and so at $\theta$ the second summand in \eqref{eq:RNChessian} becomes
    $2 \sum_{j=0}^d [Q(F(\theta)-u_0)]_j \cdot \nabla^2 F_j (\theta) = \mathrm{diag}(0,0,d(d-1) ,d(d-1) )$.
     Hence, for any $v \in \Real^4$, we see that $v^\top H(\theta) v = 2 \Vert J_F(\theta) v \Vert_Q^2 + d(d-1)  (v_3^2+v_4^2) \geq 0$. 
     Therefore, $H(\theta)$ is positive semidefinite.
    Its kernel consists of precisely those $v = (v_1,v_2,0,0)^\top$ with $J_F(\theta) v=0$;
    thus, it is spanned by $(1,-1,0,0)^\top$. 
     Along that direction, the function $F$ is constantly zero. As the Hessian $H(\theta)$ is positive definite transverse to that direction, $\theta$ is a local minimizer of $\Vert F-u_0 \Vert_Q^2$.

     We conclude the proof by constructing a local minimizer in $Z(\det W_1)$ for every $u \in \Real^{d+1}$ that is sufficiently close to $u_0$. 
     In order achieve this, we consider the function 
    $$
    G: \Real^2 \times \Real^{d+1} \longrightarrow \Real^2, (b,a;u) \longmapsto \left( \frac{\partial}{\partial b} \left\Vert F(\frac{b}{2},\frac{b}{2},a,a)- u \right\Vert_Q^2, \,  \frac{\partial}{\partial a} \left\Vert F(\frac{b}{2},\frac{b}{2},a,a)- u \right\Vert_Q^2\right)^\top.
    $$
    By construction, $G(1,0;u_0)=0$.
    Moreover, by the same calculation as above, the Jacobian of $G$ with respect to $(b,a)$ is positive definite at $(1,0;u_0)$.
    Hence, the implicit function theorem provides us with an open neighborhood $u_0 \in \mathcal{U} \subset \Real^{d+1}$ and a smooth map $(\beta,\alpha): \mathcal{U}  \to  \Real^2$ such that
$(\beta(u_0), \alpha(u_0)) = (1,0)$ and 
$G(\beta(u), \alpha(u); u )=0$ for every $u \in \mathcal{U}$. 
Finally, we set $\theta(u) := (\frac{\beta(u)}{2},\frac{\beta(u)}{2},\alpha(u),\alpha(u))$.
Replacing $u_0$ by $u$ in \eqref{eq:gradientRNC} and evaluating at $\theta(u)$ yields 
\begin{align*} 
    \nabla_{(b_1,b_2,a_1,a_2)} \Vert F - u \Vert_Q^2 \, |_{\theta(u)} = \begin{bmatrix}
        G_1(\beta(u), \alpha(u); u ) \\ G_1(\beta(u), \alpha(u); u ) \\ \frac{1}{2} G_2(\beta(u), \alpha(u); u ) \\ \frac{1}{2} G_2(\beta(u), \alpha(u); u ) 
    \end{bmatrix} = 0.
\end{align*}
Similarly, we replace $u_0$ by $u$ in \eqref{eq:RNChessian} and evaluate the Hessian $H$  at $\theta(u)$:
Since $F_j = \binom{d}{j}(a_1^jb_1+a_2^jb_2)$, we get 
\begin{align} \small
    \nabla^2 F_j(\theta(u))
    = \begin{bmatrix}
        0 & 0 & j \binom{d}{j} \alpha(u)^{j-1} & 0 \\
        0 & 0 & 0 & j \binom{d}{j} \alpha(u)^{j-1}  \\
        j \binom{d}{j} \alpha(u)^{j-1} & 0 & \!\frac{(j-1)j}{2} \binom{d}{j} \alpha(u)^{j-2} \beta(u)\! & 0 
        \\
        0 & j \binom{d}{j} \alpha(u)^{j-1} & 0 & \!\frac{(j-1)j}{2} \binom{d}{j} \alpha(u)^{j-2} \beta(u) 
    \end{bmatrix}.
\end{align}
Thus,  we see that
$$2 \sum_{j=0}^d [Q(F(\theta(u))-u)]_j \cdot \nabla^2 F_j (\theta(u)) = \begin{bmatrix}
    0&0&\lambda(u)&0 \\ 0&0&0&\lambda(u) \\
    \lambda(u)&0&\mu(u)&0 \\
    0&\lambda(u)&0&\mu(u)
\end{bmatrix}$$
for some $\lambda(u), \mu(u) \in \Real$.
Abbreviating $c_j(u) := [Q(F(\theta(u))-u)]_j$, we can write
$\lambda = 2 \sum_{j=1}^d j \binom{d}{j} c_j \alpha^{j-1} $. 
This expression appears in $G_2$:
Since $\frac{\partial}{\partial a} F(\frac{b}{2},\frac{b}{2},a,a) = b \psi'(a)$,
we see
\begin{align*}
    0 = G_2(\beta(u), \alpha(u); u) 
    = \left( 2 \beta \cdot c^\top \psi'(\alpha) \right)(u)
    = (\beta \lambda)(u).
\end{align*}
Since $\beta(u_0) = 1$, we may assume (by shrinking $\mathcal{U}$ if necessary) that $\beta(u) > 0$ for all $u \in \mathcal{U}$. 
    Thus, $\lambda=0$  on $\mathcal{U}$,  and
$H(\theta(u)) = 2 J_F^\top(\theta(u)) Q J_F(\theta(u)) + \mathrm{diag}(0,0,\mu(u),\mu(u))$.
Since $\mu(u_0) = d(d-1)$, we may assume (again by shrinking $\mathcal{U}$ if necessary) that $\mu(u) > 0$ for all $u \in \mathcal{U}$.
Therefore, for any $v \in \Real^4$, we get $v^\top H(\theta(u)) v = 2 \Vert J_F(\theta(u)) v \Vert_Q^2 + \mu(u) (v_3^2+v_4^2) \geq 0$, which shows that $H(\theta(u))$ is positive semidefinite with kernel spanned by $(1,-1,0,0)^\top$.
 As above, we conclude that $\theta(u)$ is a local minimizer of $\Vert F - u \Vert_Q^2$.
 Hence, $(\left[ \begin{smallmatrix}
    \frac{\beta(u)}{2} & \frac{\beta(u)}{2}
\end{smallmatrix} \right], \left[ \begin{smallmatrix}
    1 & \alpha(u) \\ 1 & \alpha(u)
\end{smallmatrix} \right]) \in Z(\det(W_1))$ is a local minimizer of $ \mathbf{W} \mapsto  \Vert \hat\varphi(\mathbf{W})-u \Vert_Q^2 $ for any $u \in \mathcal{U}$. 
Therefore, $\bigcup_{\mathbf{W} \in Z(\det W_1)} \mathrm{Vor}^\mathrm{loc}_{\hat\varphi,Q}(\mathbf{W}) \supset \mathcal{U}$ is full-dimensional.
\end{proof}

\section{Preliminaries}\label{sec:prelim}
Before characterizing the singular locus and relative boundary of our neuromanifolds, we introduce a variety of technical results and concepts.
The main goal of the section will be identifiability results for secants and higher order tangents.
We will formulate these in the more abstract language of \emph{$k$-very ample sheaves}. 
Regardless of this, the Veronese variety, which is the prime example of varieties obtained this way, remains our main focus.
For concreteness and accessibility, we will start with a short exposition in that special case.

\subsection{Veronese Varieties and Osculating Spaces}
We begin with a formal definition of osculating spaces generalizing the definition of tangent directions on embedded manifolds.
Afterwards, we recall their compact formulation for Veronese varieties.

\begin{definition}
\label{def: Osculating spaces}
    Let $X\subset \Proj^N$ be an embedded variety, $p\in X$ a smooth point and let $\varphi: U\to X\subset \Proj^N$ be a smooth local parametrization around $p$.
    For a non-negative integer $m\geq0$, the \emph{$m$-th osculating space} of $X$ at $p$, denoted $\Osculating{m}{p}{X}$, is the projective span of all partial derivatives of order less or equal $m$ of $\varphi$ at $\varphi^{-1}(p)$.
\end{definition}

One can verify immediately that $\Osculating{0}{p}{X}=\{p\}$ and that $\Osculating{1}{p}{X}=T_pX$ is the embedded tangent space of $X$ at $p$.
Now, we fix a vector space $V$ over $\mathbb{K}$ of dimension $n$ and an embedding degree $d$ for the Veronese variety $\Veronese{n-1}{d}$ as in Section \ref{subsect: Veronese and Secants}.
The following description is well known and follows quickly from the definition.
\begin{proposition}
\label{prop:Structure of Osculating spaces}
    Let $[f^d]\in\Veronese{n-1}{d}$ be a point on the Veronese variety and let $0\leq m\leq d$ be an integer.
    Then the $m$-th osculating space of $\Veronese{n-1}{d}$ at $[f^d]$ has the closed form
    \begin{equation*}
        \Osculating{m}{[f^d]}{\Veronese{n-1}{d}}=\{[hf^{d-m}]\mid 0\neq h\in \Sym^m(V)\}.
    \end{equation*}
\end{proposition}

\begin{proof}
    (Cf. also \cite[§2]{BallicoFontanariSecant2003})
    A local parametrization of the (affine cone) of $\Veronese{n-1}{d}$ around $f^d$ is given by $V\to\Sym^d(V), \,g\mapsto (f+g)^d$.
    Since $V$ is an affine space, a tangent direction at $0$ is the same as an element $h\in V$. Taking the differential $\ell\leq d$ times in (potentially) different directions $h_1,\dots,h_\ell$ yields 
    $$\frac{\partial^\ell}{\partial t_1\dots\partial t_\ell}(f+\sum_i t_ih_i)^d |_{t_i=0}=d\cdots(d-\ell+1)\,h_1\cdots h_\ell f^{d-\ell}.$$
    Clearly, each of these derivatives is contained inside $\{hf^{d-m}\,\mid\, h\in\Sym^m(V)\}$. Moreover, we can write any $h\in \Sym^m(V)$ as a sum of products of linear forms, so that every $hf^{d-m}$ is contained in the span of such derivatives.
\end{proof}

From this proof, we can easily deduce that points on tangents lie in the Euclidean closure of the neuromanifold of a network with two hidden neurons. In the language of tensors, this means that elements on $T\,\Veronese{n-1}{d}$ have real symmetric border rank at most 2.

\begin{corollary}
    \label{cor: tangent points are 2-limits}
    For $0\neq f\in V$, any $[hf^{d-1}]\in\Osculating{1}{[f^d]}{\Veronese{n-1}{d}}\cong T_{[f^d]}\Veronese{n-1}{d}$ lies in $\EuclClosure{\sigma_2^0(\Veronese{n-1}{d})}$.
    More precisely, it is the limit of a one-parameter family of two points,
    i.e., there are maps $p_1,p_2:\EpsInterval\to\Veronese{n-1}{d}$ and coefficients $c_1,c_2:\EpsInterval\setminus \{0\}\to\Real$ such that 
    $$[hf^{d-1}]=\left[\lim_{t\to0}\ (c_1(t)p_1(t)+c_2(t)p_2(t))\right].$$
\end{corollary}

\begin{proof}
    Pick $c_1(t)=-c_2(t)=1/t$, $p_1(t)=f^d$ and $p_2(t)=(f+t\;h/d)^d$.
\end{proof}

\subsection{\texorpdfstring{$k$}{k}-Very Ample Sheaves, Embeddings and their Osculating Spaces}

In this section, we recall the concepts of $k$-very ampleness, $k$-jet ampleness, and linear spans of closed subschemes. 
In the second half, we prove compatibility results of linear spans with scheme theoretic unions and intersections, which then yield identifiability results on osculating spaces.

\miniHeading{$k$-very Ample Line Bundles and Osculating Spaces in General}
We have defined the Veronese embedding $\nu_d:\Proj^{n-1}\to \Proj^N$ through an inclusion of vector spaces.
In fact, this is a special instance of an embedding defined through a line bundle.
In general, when $X$ is a proper variety over a field $\mathbb{K}$, in our cases always of characteristic zero, a line bundle $\mathcal{L}$ on $X$ induces a rational map
\begin{equation}
\label{eq: rat map from global sections of lb}
\nu: X\dashrightarrow \Proj(\Gamma(X,\mathcal{L})^\vee).
\end{equation}
Here, we used the notation $\Gamma(X,\mathcal{L})$ for the $\mathbb{K}$-vector space global sections of $\mathcal{L}$ on $X$, $\Gamma(X,\mathcal{L})^\vee$ for its $\mathbb{K}$-dual and we adopt the convention that for a $\mathbb{K}$-vector space $V$,  $\Proj(V)=\homSpec(\Sym^*(V^\vee))$. 
This has the benefit that applying $\Proj(-)$ preserves the direction of maps and one can check that on $\mathbb{K}$-rational points this (rational) map agrees with the usual induced (rational) map.

Classical properties of the line bundle $\mathcal{L}$ are base-point-freeness ($\nu$ becomes a regular map) and very-ampleness ($\nu$ becomes a closed immersion).
In this article we will also make use of the following notion, adapted from \cite{beltrametti1993k}.

\begin{definition}
\label{def: geom k-very ample}
    Let $k\geq 1$ be an integer and denote by $\bar{\mathbb{K}}$ an algebraic closure of $\mathbb{K}$. The line bundle $\mathcal{L}$ on $X$ is called \emph{geometrically $k$-very ample} if for any zero-dimensional, degree (/length) $(k+1)$-subscheme $Z\subset X_{\bar {\mathbb{K}}}$, the canonical induced map $\Gamma(X_{\bar {\mathbb{K}}}, \mathcal{L}_{\bar {\mathbb{K}}})\to \Gamma(Z,\mathcal{L}_{\bar {\mathbb{K}}}|_Z)$ is surjective.
\end{definition}
When $\mathbb{K}$ is already algebraically closed, we simply say \emph{$k$-very ample}. Note that in the case of $\mathbb{K}=\mathbb C$ this is precisely the definition at the beginning of §2.3 in \cite{beltrametti1993k}.

\begin{example}
    The for us most useful example of a geometrically $k$-very ample bundle is the line bundle $\mathcal{O}(d)$ on $\Proj^{n-1}_\Real$ for any $n\geq 2$ and $d\geq k$
    \cite[Corollary 2.1]{beltrametti1993k}.
\end{example}

\begin{remarks}
\label{rem: to k-very ample}
\begin{enumerate}[(a)]
    \item Note that a geometrically $k$-very ample bundle is also geometrically $\ell$-very ample for all $0\leq \ell\leq k$. 
    To see this, it suffices to prove that the restriction of global sections of a line bundle $\mathcal{L}$ on a zero-dimensional degree $k$ scheme $Z$ along a closed immersion $Z'\subset Z$ (with $Z'$ of degree $\ell$) is surjective.
    This is a consequence of dimensional cohomology vanishing, applied to the map of sheaves $\mathcal{L}\to \mathcal{L}|_{Z'}$ which is surjective because $\mathcal{L}$ is a line bundle and $Z'\subset Z$ is a closed immersion.
    \label{rem: to k-very ample: restr of 0-dim is surj}
    
    \item Observe that a geometrically $0$-very ample line bundle is globally generated, hence base-point free and that a geometrically $1$-very ample line bundle is very ample. In particular, a geometrically $1\leq k$-very ample line bundle induces a closed immersion $\nu:X\hookrightarrow \Proj(H^\vee)$.
\end{enumerate}
\end{remarks}

From now on, we assume that $\mathcal{L}$ is very ample and we denote the image of $X$ under $\nu$ by $W$.
Next, we want to generalize the linear span of finitely many points. We do this in the general setting of a (not necessarily reduced) zero-dimensional closed subscheme $Z\subset X$.
As in definition \ref{def: geom k-very ample}, there is a canonical map 
$H=\Gamma(X,\mathcal{L})\to \Gamma(Z,\mathcal{L}|_Z)=H_Z$ which gives rise to a commutative diagram
\begin{equation}
\label{diag: lin subspaces induced by zero-dim subscheme}
    \begin{tikzcd}
        X \ar[r, hook, "\nu_{\mathcal{L}}"] & \Proj(H^\vee) \\
        Z \ar[u, hook] \ar[r, hook, "\nu_{\mathcal{L}|_Z}"'] &
        \Proj(H_Z^\vee) \ar[u, dashed]
    \end{tikzcd}
\end{equation}
Because the map of rings giving the right vertical map comes from the map of vector spaces, one can check that its image is a linear subspace of $\Proj(H^\vee)$. 
We denote this linear subspace by $\langle\nu(Z)\rangle$.

Note that when $H\to H_Z$ is surjective and the zero-dimensional scheme $Z$ has length $\ell$, then $\dim_\mathbb{K} H_Z=\ell$ and the right vertical map in \eqref{diag: lin subspaces induced by zero-dim subscheme} becomes a closed immersion. Hence we know that $\langle\nu(Z)\rangle$ is of (projective) dimension $\ell-1$.

\begin{remarks}
\label{rem: lin span}
    \begin{enumerate}[(a)]
        \item When $\mathcal{L}$ is geometrically $k$-very ample, this construction gives rise to a map $\langle\nu(\bullet)\rangle:\operatorname{Hilb}^{k+1}(X)\to \operatorname{Gr}(k, \Proj(H^\vee))$. 
        Here $\operatorname{Hilb}^{k+1}(X)$ denotes the Hilbert scheme of zero-dimensional, degree $(k+1)$-subschemes of $X$ and
        $\operatorname{Gr}(k, \Proj(H)^\vee))$ is the Grassmannian of  projective-$k$-dimensional linear subspaces of $\Proj(H^\vee)$.
        Properties of this map were considered in \cite{catanese1990d}.
        
        \item When $A_\bullet$ is an $\mathbb N_0$-graded $\mathbb{K}$-algebra, one can define the \emph{linear span} of a closed subscheme $Y\subset \homSpec(A_\bullet)$:
        When $I\subset A_\bullet$ is the \emph{saturated}, homogeneous vanishing ideal of $Y$, then the linear span $\langle Y\rangle$ is the scheme corresponding to the ideal generated by $I_1=I\cap A_1$, the linear part of $I$.
        
        Using $\nu$ to view a zero-dimensional closed subscheme $Z\subset X$ as closed subscheme $\tilde Z\subset\Proj(H^\vee)$, we can take the linear span of $\tilde Z$ in this intrinsic way. One may check that the linear span of $\tilde Z$ coincides with $\langle\nu(Z)\rangle$.
        \label{rem: lin span: general proj space}
    \end{enumerate}
\end{remarks}

We have now collected the necessary notions to define osculating spaces also in the more general situation.

\begin{definition}
\label{def: fat pt and osc space}
    Let $X$ be a proper $\mathbb{K}$-variety as before and $\mathcal{L}$ a very ample line bundle such that $\nu:X\to \Proj(\Gamma(X,\mathcal{L})^\vee)$ is a closed immersion. Denote the image variety by $W$.
    Let $p\in X$ be a closed point and $m\geq 0$ a non-negative integer. 
    Let $p^{(m)}\subset X$ denote the \emph{$m$-fat point}, which is the closed subscheme of $X$ given by the vanishing ideal (sheaf) $\mathfrak m_p^{m+1}$, where $\mathfrak m_p\subset \mathcal{O}_X$ is the ideal (sheaf) associated to the reduced, closed point $p$.
    The \emph{$m$-th osculating space of $X$ and $\mathcal{L}$ at $p$} is then defined as $\Osculating{m}{p}{W}=\langle\nu(p^{(m)})\rangle$, the linear span of the image of the $m$-fat point of $p$.
\end{definition}

Observe that in the above definition we have not assumed $\mathcal{L}$ to be geometrically $k$-very ample for any particular $k\geq 2$, just as we have not made any requirements on non-vanishing of derivatives in definition \ref{def: Osculating spaces}.
In both cases, osculating spaces could have dimension less than the expected one, although in our situation of the Veronese variety this is not the case.
The reason for this is best explained through the following notion which is closely related to that of $k$-very ampleness and can also be found in \cite[§2.2]{beltrametti1993k} for $\mathbb{K}=\mathbb{C}$.

\begin{definition}
    \label{def: jet ample}
    Let $X$, $\bar {\mathbb{K}}$ and $\mathcal{L}$ be as usual and $k$ an integer. 
    The line bundle $\mathcal{L}$ is called \emph{geometrically $k$-jet ample} if the canonical restrictions $\Gamma(X_{\bar {\mathbb{K}}}, \mathcal{L}_{\bar {\mathbb{K}}})\to \Gamma(Z,\mathcal{L}_{\bar {\mathbb{K}}}|_Z)$
    are surjective for closed subschemes $Z\subset X_{\bar {\mathbb{K}}}$ of the form $Z=p_1^{(m_1)}\cup \dots\cup p_s^{(m_s)}$, where $p_i\in X_{\bar {\mathbb{K}}}$ are distinct closed points and the multiplicities $m_i\geq 0$ satisfy $\sum_i (m_i+1)=k+1$.
\end{definition}

The definition directly implies that for a geometrically $k$-jet ample bundle $\mathcal{L}$, the osculating spaces up to order $k$ have the expected dimension $\dim_\mathbb{K} H_{p^{(k)}}=\binom{n+k}{n}$, where $n$ is the dimension of $X$.
Our prime example $\Veronese{n-1}{d}$ over $\Real$ satisfies this property because $\mathcal{O}(d)$ is not only geometrically $d$-very ample, but also geometrically $d$-jet ample \cite[Corollary 2.1]{beltrametti1993k}.

In general, $k$-jet ample implies $k$-very ample, while $k$-very ample implies $\tau$-jet ample for $\tau$ satisfying $\binom{\tau +n}{n}\leq k+1$, see \cite[Prop. 2.1, 2.2]{beltrametti1993k}.
If $\mathbb{K}=\mathbb{C}$ and $X$ is a smooth toric variety (like $\Proj^{n-1}_\mathbb{C}$) \cite[Prop. 4.5]{rocco1999generation} shows that $k$-jet ample and $k$-very ample are equivalent.

\miniHeading{Properties of the Span and Identifiability of Osculating Spans}
\label{sect: identifiability higher osculating}
After introducing our toolbox, we will now apply it to prove identifiability results for secants and osculating spaces. By this we mean the absence of non-trivial intersection points.
This result will follow directly from the following, more general results about the linear span defined earlier.
Recall that we use the notation $H=\Gamma(X,\mathcal{L})$ and $H_Z=\Gamma(Z,\mathcal{L}|_Z)$.
\begin{lemma}
\label{lem: nu span and union, intersection}
    Let $X$ be a proper $\mathbb{K}$-variety and $\mathcal{L}$ a very ample line bundle on $X$  such that the induced morphism $\nu:X\hookrightarrow \Proj(H^\vee)$ is a closed immersion. 
    Let $Z,Z'\subset X$ be zero-dimensional subschemes of $X$ with $Z\subset Z'$.
    Then there is an inclusion of linear subspaces
    $\langle\nu(Z)\rangle \subset\langle\nu(Z')\rangle$.
    
    Moreover, if $A,B\subset X$ are zero-dimensional subschemes of $X$ such that the restriction $H\to H_{A\cup B}$ of $\mathcal{L}$ to the scheme theoretic union of $A$ and $B$ is surjective, then there are equalities 
    \begin{thmenum}
        \item $\langle\nu(A\cup B)\rangle = \langle\nu(A)\rangle+\langle\nu(B)\rangle$ and
        \item $\langle\nu(A\cap B)\rangle = \langle\nu(A)\rangle \cap \langle\nu(B)\rangle$.
    \end{thmenum}
    Here we take the scheme-theoretic union and intersection of $A$ and $B$ on the left 
    and the span and intersection of linear spaces on the right.
\end{lemma}

\begin{proof}
    The first statement follows from functoriality of restriction / pullbacks.

    For the other statements, observe that also the restrictions of $\mathcal{L}$ to $A$, $B$ and $A\cap B$ are surjective
    (compare with Remark \ref{rem: to k-very ample} \ref{rem: to k-very ample: restr of 0-dim is surj}).
    Thus, all induced maps between projective spaces are linear closed immersions. 
    Observe that by the first part, all linear spaces occurring in (i) and (ii) live inside $\langle\nu(A\cup B)\rangle$, which we identify with $\Proj(H_{A\cup B}^\vee)$. 
    Thus, it suffices to prove (i) and (ii) in this projective space. To ease notation, let us write 
    $$\rho^Z_{Z'}:H_Z\to H_{Z'}$$
    for the restriction along $Z'\subset Z$
    and suitable $Z, Z'\in \{A, B, A\cup B, A\cap B\}$.
    Before we begin, note that there is a short exact sequence of $\mathcal{O}_{A\cup B}$-modules (\cite[Lemma 0C4J]{stacks-project})
    $$
    0\to \mathcal{O}_{A\cup B}\to \mathcal{O}_A\times \mathcal{O}_B\to \mathcal{O}_{A\cap B}\to 0
    $$
    which gives rise to a short exact sequence of $\mathbb{K}$-vector spaces (recall that $\mathcal{L}|_{A\cup B}$ is locally free)
    \begin{equation}
    \label{eq: SES on global sections A, B cup cap}
    \begin{tikzcd}[column sep = 5.5em]
        0 \longrightarrow
        H_{A\cup B} \ar[r, "{(\rho^{A\cup B}_A,\, \rho^{A\cup B}_B)}"] &
        H_A\oplus H_B \ar[r, "{(\rho_{A\cap B}^A,\,-\rho_{A\cap B}^B)}"] &
        H_{A\cap B} \longrightarrow 0.
    \end{tikzcd}
    \end{equation}
    
    (i): The inclusion $\langle\nu(A)\rangle+\langle\nu(B)\rangle\subset \langle\nu(A\cup B)\rangle $ is clear.
    To show the opposite direction, we will prove $\langle\nu(A)\rangle+\langle\nu(B)\rangle =\Proj (H_{A\cup B}^\vee)$. Hence we want to see that the span of $\langle\nu(A)\rangle\cup \langle\nu(B)\rangle$ is everything. 
    Understanding the span as explained in Remark \ref{rem: lin span} \ref{rem: lin span: general proj space}, we want to prove that the intersection of the (saturated) ideals cutting out $\langle\nu(A)\rangle $ and $ \langle\nu(B)\rangle$ has zero degree 1 term. 
    By construction, the vanishing ideals of these linear spaces are precisely the ideals in $\Sym^* H_{A\cup B}$ generated by the kernels of the $\mathbb{K}$-linear restriction maps 
    $\rho^{A\cup B}_A$ and $\rho^{A\cup B}_B$.
    But injectivity of the left-hand map in \eqref{eq: SES on global sections A, B cup cap} is equivalent to the intersection of these kernels being is zero, hence so is the degree 1 part of the induced ideals.
    
    (ii): Again, the inclusion $\subset$ is free.
    We show the opposite inclusion similarly to above, by proving that the sum of the vanishing ideals defining $\langle\nu(A)\rangle$ and $\langle\nu(B)\rangle$ contains the vanishing ideal of $\langle\nu(A\cap B)\rangle$. 
    As before, it suffices to prove $\ker\rho^{A\cup B}_{A\cap B}\subset \ker(\rho^{A\cup B}_A)+\ker(\rho^{A\cup B}_B)$.
    Let $w\in \ker \rho^{A\cup B}_{A\cap B}$ and let $(a,b)$ be its image in $H_A\oplus H_B$. By assumption, the images of $a$ and $b$ under the respective restrictions to $H_{A\cap B}$ are zero.
    Hence, $(a,0), (0,b)\in H_A\oplus H_B$ are in the kernel of the right-hand side map in \eqref{eq: SES on global sections A, B cup cap}.
    Therefore, they have lifts $w_1,w_2\in H_{A\cup B}$. By construction, $\rho^{A\cup B}_B(w_1)=0$ and similarly $\rho^{A\cup B}_A(w_2)=0$, so $w_1+w_2 \in (\ker \rho^{A\cup B}_B)+ (\ker \rho^{A\cup B}_A)$. Since by construction the images of $w_1+w_2$ and $w$ in $H_A\oplus H_B$ are the same and this map is injective, as \eqref{eq: SES on global sections A, B cup cap} is short exact, we obtain $w=w_1+w_2$ as desired.
\end{proof}

The following summarizes how we will usually employ the result on identifiability.

\begin{corollary}
\label{cor: identifiability for very ample and jet ample}
    Let $X$ be a proper $\mathbb{K}$-variety and $\mathcal{L}$ a very ample line bundle on $X$ such that the induced morphism $\nu:X\hookrightarrow \Proj(\Gamma(X,\mathcal{L})^\vee)$ is a closed immersion.
    \begin{thmenum}
    \item Assume $\mathcal{L}$ is geometrically $(2k-1)$-very ample and let $p_1,\dots, p_k$ and $q_1,\dots, q_k$ be closed, pairwise distinct $\mathbb{K}$-rational points of $X$. Then the intersection $\langle p_1,\dots, p_k\rangle\cap \langle q_1,\dots, q_k\rangle$ is trivial.
    \item Assume $\mathcal{L}$ is geometrically $(2k-1)$-jet ample. 
    Let $q_1,\dots,q_r, p_1,\dots,p_s\in X$ be closed, $\mathbb{K}$-rational points, each family consisting of distinct points and $a_1,\dots,a_r,b_1,\dots,b_s$ positive integers. 
    If
    $\sum_ia_i+\sum_j b_j\leq 2k$,
    then, after reordering the points such that $q_j=p_j$ for $j=1,\dots,R$, $0\leq R\leq \min\{r,s\}$ and all remaining points $q_{R+1},\dots,q_r, p_{R+1},\dots, p_s$ are distinct, it holds
    \begin{equation}
    \label{eq:Intersection of osculating spans is trivial}
        \left(\sum_{i=1}^r\Osculating{a_i-1}{q_i}{W}\right) \cap 
        \left(\sum_{j=1}^s \Osculating{b_j-1}{p_j}{W} \right)
        =
        \sum_{\ell=1}^R \Osculating{\min\{a_\ell, b_\ell\}-1}{q_\ell}{W}.
    \end{equation}
    Here we use $\sum$ to denote the projective span and we adopt the convention that the right-hand side is empty if $R=0$.
    \end{thmenum}
\end{corollary}

\begin{remark}
\label{rem: Reformulation identifiability k=2 Veronese}
    While in this generality part (ii) in the above corollary can be difficult to untangle, the case $k=2$ for the Veronese variety $\Veronese{n-1}{d}$ can be formulated as follows:
    \begin{enumerate}[label={\textnormal{\alph*)}}, itemsep=0pt, topsep=1ex, leftmargin=3em
    ]
        \item When $d\geq2$, no tangent line is also a secant line.
        \item When $d\geq3$, tangent lines and secant line intersect at most in $\Veronese{n-1}{d}$ itself.
        \item When $d\geq3$, no two tangent lines through different points intersect.
    \end{enumerate}
\end{remark}

\section{Singularities} \label{sec:sing}
In this section, we focus on characterizing  smooth and singular points of secant varieties of varieties that are embedded via sufficiently very ample line bundles.
For secant varieties of Veronese varieties, which form the most important case, characterizing the singular locus is fairly subtle; see \cite{FurukawaHan2025,choi2025singularities} and the references therein.
Indeed, a complete characterization is, to the best of our knowledge, only known in the following cases:
\begin{itemize}
    \item $n \leq 2$ (i.e., the case where the Veronese variety is a rational normal curve) \cite{IK99},
    \item $d=2$ (i.e., the degree of the Veronese embedding is $2$) \cite{IK99},
    \item $k \leq 3$ (which corresponds to the cases of secant lines and secant planes) \cite{Kanev1999,Han18},
    \item $d \geq 2k-1$ and one of the following holds: $n \leq 4$, or $k \leq 14$, or $k=15$ and $n \in \{5,6\}$ \cite[Corollary E]{choi2025singularities}.
\end{itemize}
For most cases listed above, the singularities arise precisely from lower-dimensional secants (i.e., subnetworks as in Definition~\ref{def:subnet}); additional singularities arise only in the following cases:
$k=3$, $d=4$, $n \geq 4$
or
$k \geq 6$, $d \geq 2k-1$, $n \geq 5$.
In some cases, these additional singularities lie on the neuromanifold $\Mcal$, while in other cases they only lie on its Zariski boundary.
For all other ranges of $n,k,d$ not listed above, only partial results on those additional singularities (and whether they are located on the neuromanifold itself or only on its boundary) are known.
For instance, the authors of \cite{FurukawaHan2025} conclude that ``there is no general idea or clear consensus on the singular locus of an arbitrary higher secant variety of any Veronese variety yet''.

\begin{remark}
\label{rem: any field}
Throughout this section, we will assume that the base field $\mathbb{K}$ is algebraically closed.
However, the results hold over any field $\mathbb{K}$ of characteristic zero, with very ampleness understood geometrically as in Definition~\ref{def: geom k-very ample}.
Indeed, smoothness and singularity are preserved by field extensions \cite[Lemma 02UQ]{stacks-project}, so they can be checked after base change to an algebraic closure of $\mathbb{K}$.
\end{remark}

In the setting and notation of the previous section, let $X$ be a proper $\mathbb{K}$-variety, $k\geq 2$ an integer and $\mathcal{L}$ a $(k-1)$-very ample line bundle on $X$.
Recall from Remark \ref{rem: lin span} that taking linear spans gives rise to a map
\begin{equation*}
    \langle\nu(\bullet)\rangle:\operatorname{Hilb}^{k}(X)\to \operatorname{Gr}(k-1, \Proj(H^\vee)).
\end{equation*}
Consider the incidence\footnote{The incidence $I$ is closed, since it is the pullback of the universal family over the Grassmannian, which is closed inside $\operatorname{Gr}(k-1,\Proj(H^\vee))\times \Proj(H^\vee)$, under the map $\langle\nu(\bullet)\rangle\times \operatorname{id}$.}
\begin{equation*}
    I := \big\{ (Z, x) \in \operatorname{Hilb}^{k}(X) \times \Proj(H^\vee) \mid x \in \langle \nu(Z) \rangle \big\}
\end{equation*}
together with its projection $\pi: I \to \Proj(H^\vee)$.
We write $\pi(I)$ for the scheme-theoretic image of $\pi$.
Since $\operatorname{Hilb}^{k}(X)$ is proper, its underlying set is the union of the linear spans $\langle\nu(Z)\rangle$ of all zero-dimensional closed subschemes $Z\subset X$ of degree $k$, which is sometimes referred to as the \emph{$k$-th cactus variety} of $W$ \cite{buczynska2010secant}.
Moreover, consider the locus $I^0 \subset I$ of those $(Z,x)$, where $Z$ consists of $k$ distinct smooth points of $X$ and $x \notin \langle \nu(Z') \rangle$ for every $Z' \subsetneq Z$.

Note that $I^0$ is smooth.
Indeed, the open subset of the incidence where $Z$ consists of $k$ distinct smooth points of $X$ is smooth, since it is a projective bundle over a smooth open subset of $\operatorname{Hilb}^{k}(X)$.
Now, $I^0$ is open in this subset: given $Z$, the condition that $x \notin \langle \nu(Z') \rangle$ for every $Z' \subsetneq Z$ defines a copy of $\mathbb{G}_m^{k}/\mathbb{G}_m \cong \mathbb{G}_m^{k-1}$, namely the open torus in $\langle \nu(Z) \rangle \cong \Proj^{k-1}$, since it encompasses precisely the linear combinations of the points in $\nu(Z)$ with all coefficients non-vanishing, up to a common scalar.

Observe moreover that, up to the ordering of the $k$ points, $I^0$ is an open dense subset of the incidence variety that we used to define the secant variety in Section \ref{subsect: 3 Lives}.
Thus, the scheme-theoretic image of $I^0\overset{\pi}{\to} \Proj(H^\vee)$ is set-theoretically the $k$-th secant variety $\sigma_k(W)$.
Since $I^0$ is smooth over a field, it is reduced and therefore also its scheme-theoretic image is reduced \cite[Lemma 056B]{stacks-project}; hence it is also scheme-theoretically the secant variety.

\begin{theorem}
\label{thm:singShallow}
    Assume that $\mathcal{L}$ is $(2k-1)$-very ample. Then the following hold:
    \begin{thmenum}
        \item The set-theoretic image $\pi(I^0)$ of $I^0$ under $\pi$ is an open subset of $\pi(I)$ and $\pi^{-1}(\pi(I^0))=I^0$.
        \item The restriction $\pi|_{I^0}:I^0\to \pi(I^0)$ is an isomorphism of schemes, where $\pi(I^0)$ is equipped with the open subscheme structure of $\pi(I)$.
    \end{thmenum}
    In particular, $\pi(I^0)$ is smooth.
\end{theorem}

\begin{proof}
    (i): We first show that $\pi^{-1}(x) = \{(Z,x)\}$ for every $(Z,x) \in I^0$.\footnote{Here and in the following, it suffices to consider closed points, since all sets involved are constructible.}
    Indeed, assume that $x \in \langle \nu(Z') \rangle$ for some $Z' \neq Z$.
    Since the scheme-theoretic union $Z\cup Z'$ has degree at most $2k$ and $\mathcal{L}$ is $(2k-1)$-very ample, the restriction $H\to H_{Z\cup Z'}$ is surjective (cf. Remark \ref{rem: to k-very ample}).
    Hence, Lemma \ref{lem: nu span and union, intersection} (ii) yields
    $$x \in \langle \nu(Z) \rangle \cap \langle \nu(Z') \rangle = \langle \nu(Z \cap Z') \rangle.$$
    But $Z \cap Z' \subsetneq Z$, because $Z$ and $Z'$ are distinct and of the same degree, which contradicts the definition of $I^0$.

    The above shows $\pi^{-1}(\pi(I^0))=I^0$ and hence also $\pi(I\setminus I^0) = \pi(I)\setminus\pi(I^0)$.
    Now, $\pi:I\to \Proj(H^\vee)$ is proper, as it is the composition of the closed immersion $I\hookrightarrow \operatorname{Hilb}^{k}(X)\times \Proj(H^\vee)$ and the projection $\operatorname{Hilb}^{k}(X)\times \Proj(H^\vee)\to \Proj(H^\vee)$, which is the pullback of the projective structure morphism of $\operatorname{Hilb}^{k}(X)$.
    Since $I^0$ is open in $I$, the set $\pi(I\setminus I^0)$ is therefore closed, so that $\pi(I^0)$ is open in $\pi(I)$.
    In particular, $\pi$ pulls back to a proper morphism of schemes $\pi|_{I^0}:I^0\to \pi(I^0)$.
    \smallskip

    (ii): We first show that $\pi|_{I^0}$ is unramified.
    For this, it suffices to show that the differential of $\pi|_{I^0}$ is injective at the closed points of $I^0$, which are all $\mathbb{K}$-rational since $\mathbb{K}$ is algebraically closed (cf. \cite[Lemma 0B2G]{stacks-project}).
    Fix such a point $(Z,x) \in I^0$.
    In an (\'etale) chart around it, we can write $Z=\{p_1, \ldots, p_{k} \}$ and $x = \big[\sum_{i} a_i\, \hat\nu(p_i)\big]$ with $a_i \neq 0$, where $\hat\nu$ denotes a local lift of $\nu$ to $H^\vee$ around the points $p_i$.
    A tangent vector to $I^0$ at $(Z,x)$ can then be represented as $(\dot{p}_1, \ldots, \dot{p}_{k}; \dot{a}_1, \ldots, \dot{a}_{k})$, where $\dot p_i$ is a tangent vector to $X$ at $p_i$ and $\dot a_i\in \mathbb{K}$.
    If this vector lies in the kernel of the differential of $\pi$ at $(Z,x)$, then
    \begin{equation}
    \label{eq: kernel of differential of pi}
        \sum_{i=1}^{k}\left((\dot a_i-\lambda a_i)\,\hat\nu(p_i)+a_i\,d\hat\nu_{p_i}(\dot p_i)\right)=0
    \end{equation}
    for some scalar $\lambda\in \mathbb{K}$.
    The $i$-th summand lies in (the affine cone over) the linear span $\langle\nu(Z_i)\rangle$, where $Z_i\subset X$ is the closed subscheme of degree at most $2$ supported at $p_i$ that is defined by $\dot p_i$, i.e., the scheme-theoretic image of the morphism $\Spec(\mathbb{K}[\varepsilon]/(\varepsilon^2))\to X$ corresponding to the tangent vector $\dot p_i$.
    As the $Z_i$ have pairwise disjoint supports, their scheme-theoretic union has degree $\sum_i\deg(Z_i)\leq 2k$.
    Hence, by $(2k-1)$-very ampleness and Lemma \ref{lem: nu span and union, intersection} (i), the sum of the spans $\langle\nu(Z_i)\rangle$ has the maximal possible dimension $\sum_i\deg(Z_i)-1$, i.e., these spans are linearly independent.
    Thus, every single summand in \eqref{eq: kernel of differential of pi} vanishes, that is, $(\dot a_i-\lambda a_i)\,\hat\nu(p_i)+a_i\, d\hat\nu_{p_i}(\dot p_i) = 0$ for every $i$ and, modulo $\hat\nu(p_i)$, we have $a_i\, d\hat\nu_{p_i}(\dot p_i) = 0$.
    Since $a_i \neq 0$ and $\nu$ is a closed immersion, we conclude $\dot{p}_i = 0$, and hence $\dot a_i = \lambda a_i$, for every $i$.
    But $(a_1, \ldots, a_{k})$ are homogeneous coordinates on the fiber $\langle \nu(Z) \rangle \cong \Proj^{k-1}$ (as $x \in \Proj(H^\vee)$ is only defined up to scalar, which is also why $\lambda$ appears), so $\dot a$ is only defined modulo $a$, and $\dot a = \lambda a$ is the zero tangent vector.
    Thus, the tangent vector is trivial, the differential of $\pi$ has trivial kernel at every closed point of $I^0$, and $\pi|_{I^0}$ is unramified.
    \smallskip

    Note that $I^0$ and $\pi(I^0)$ are of finite type over $\mathbb{K}$, as they are open subschemes of projective $\mathbb{K}$-schemes.
    A proper, unramified morphism between such schemes that is injective on closed points is a closed immersion\footnote{Such a morphism is universally injective, since it is injective on closed points and $\mathbb{K}$ is algebraically closed \cite[Exercise 11.2.Q (b)]{Vakil}. Now the claim is \cite[Lemma 04XV]{stacks-project}. Compare also with Zariski's main theorem.}, and thus an isomorphism onto its scheme-theoretic image.
    This scheme-theoretic image is precisely $\pi(I^0)$, because the scheme-theoretic image under the proper (and thus quasi-compact) morphism $\pi$ behaves well under restriction to open subschemes and since $\pi^{-1}(\pi(I^0))=I^0$ by (i) (see e.g. \cite[Lemma 01R8 (3)]{stacks-project}).
\end{proof}

Theorem \ref{thm:singShallow} shows that the open subscheme $\pi(I^0)$ of the cactus variety $\pi(I)$ is smooth.
In fact, the same holds for the corresponding points of the secant variety $\sigma_k(W)$, which we identified above with the scheme-theoretic image of $I^0\overset{\pi}{\to} \Proj(H^\vee)$.

\begin{corollary}
\label{cor: smooth points of secant variety}
    Assume that $\mathcal{L}$ is $(2k-1)$-very ample.
    Then $\pi(I^0)$ is an open subscheme of the secant variety $\sigma_k(W)$.
    In particular, $\sigma_k(W)$ is smooth at every point of $\pi(I^0)$.
\end{corollary}

\begin{proof}
    By Theorem \ref{thm:singShallow} (i), there is an open subset $U\subset \Proj(H^\vee)$ with $U\cap \pi(I)=\pi(I^0)$ and $\pi^{-1}(U)=I^0$.
        Thus, the open subscheme $\pi(I^0)=\pi(I)\cap U$ of $\pi(I)$ is the scheme-theoretic image of $I^0\overset{\pi}{\to} U$ by \cite[Lemma 01R8 (3)]{stacks-project}.
    Applying the same result to the morphism $I^0\overset{\pi}{\to} \Proj(H^\vee)$, whose scheme-theoretic image is $\sigma_k(W)$, shows that the scheme-theoretic image of $I^0\overset{\pi}{\to} U$ is also $\sigma_k(W)\cap U$.
    Hence, $\pi(I^0)=\sigma_k(W)\cap U$ is an open subscheme of $\sigma_k(W)$, which is smooth by Theorem \ref{thm:singShallow}.
\end{proof}

Conversely, it is classically well known that the points of the lower secant variety $\sigma_{k-1}(W)$ are singular points of $\sigma_k(W)$, i.e.,
\begin{equation*}
    \sigma_{k-1}(W)\subset \operatorname{Sing}(\sigma_k(W)),
\end{equation*}
unless $\sigma_k(W)$ fills up the whole linear span of $W$; see \cite[Section 1]{FurukawaHan2025} and the references therein.
Note that the linear span of $W$ is the whole ambient space $\Proj(H^\vee)$, since $\nu$ is induced by all global sections of $\mathcal{L}$.
The reason for this inclusion is that, for a point $z\in \sigma_{k-1}(W)$, every line through $z$ and a point of $W$ is contained in $\sigma_k(W)$, so that the tangent space of $\sigma_k(W)$ at $z$ contains $W$ and hence is the whole ambient space.
Combining this with Corollary \ref{cor: smooth points of secant variety}, we can determine precisely which points on secants through $k$ points of $W$ are singular points of the secant variety~$\sigma_k(W)$.

\begin{corollary}
\label{cor: singular points on secants}
    Assume that $X$ is smooth, that $\mathcal{L}$ is $(2k-1)$-very ample and that $\sigma_k(W)\neq \Proj(H^\vee)$, i.e., $\dim_\mathbb{K} H> k(\dim X+1)$.
    Then a point lying on a secant through $k$ points of $W$ is a singular point of $\sigma_k(W)$ if and only if it lies on a secant through $k-1$ points of $W$.
    In other words,
    \begin{equation*}
        \operatorname{Sing}(\sigma_k(W))\cap \sigma_k^0(W)=\sigma_{k-1}^0(W).
    \end{equation*}
\end{corollary}

\begin{proof}
    By Theorem \ref{thm:singShallow} and Corollary \ref{cor: smooth points of secant variety}, the secant variety $\sigma_k(W)$ contains $\pi(I^0)\cong I^0$ as a dense open subscheme and thus has dimension $\dim I^0=k\dim X+k-1$, whereas $\Proj(H^\vee)$ has dimension $\dim_\mathbb{K} H-1$.
    This shows that the two formulations of the last assumption are equivalent.

    Clearly, $\sigma_{k-1}^0(W)\subset \sigma_k^0(W)$, and every point of $\sigma_{k-1}^0(W)\subset \sigma_{k-1}(W)$ is a singular point of $\sigma_k(W)$ by the classical fact recalled above.
    Conversely, let $x\in \sigma_k^0(W)\setminus \sigma_{k-1}^0(W)$, i.e., $x\in \langle \nu(p_1),\dots,\nu(p_k)\rangle$ for some points $p_1,\dots,p_k\in X$, but $x$ does not lie on any secant through $k-1$ points of $W$.
    Then the points $p_i$ are pairwise distinct and $x\notin \langle\nu(Z')\rangle$ for every $Z'\subsetneq Z:=\{p_1,\dots,p_k\}$.
    As $X$ is smooth, this means that $(Z,x)\in I^0$, and hence $x$ is a smooth point of $\sigma_k(W)$ by Corollary \ref{cor: smooth points of secant variety}.
\end{proof}

\smallskip\noindent
Finally, we apply Corollary~\ref{cor: singular points on secants} to the Veronese embedding, which corresponds to the neuromanifold of shallow, single-output, monomial MLPs.

\begin{corollary}
\label{cor: sing neuromanifold}
    Let $\Mcal=\sigma_{k,\Real}^0(\Veronese{n-1}{d})$ be the neuromanifold of the shallow, single-output, monomial MLP with layer widths $(n,k,1)$ and activation degree $d$, and assume that $d\geq 2k-1$ and $(n,d)\neq(2,2k-1)$.
    Then the functions parametrized by subnetworks coincide exactly with the singular points of the neuromanifold, i.e.,
    \begin{equation*}
        \operatorname{Sing}\big(
        \ZarClosure{\Mcal}
        \big)\cap\Mcal
        = \sigma_{k-1,\Real}^0(\Veronese{n-1}{d})
        = \big\{\varphi(\mathbf W) \mid \mathbf W \text{ is a subnetwork}\big\}.
    \end{equation*}
\end{corollary}
\begin{proof}
By \eqref{eq:nmfVer}, the secant variety $\sigma_{k,\Real}(\Veronese{n-1}{d})$ is the Zariski closure of $\Mcal$.
By Remark~\ref{rem: any field}, we can apply Corollary~\ref{cor: singular points on secants} over $\mathbb{K}=\Real$ to the smooth variety $X=\Proj^{n-1}$ and the line bundle $\mathcal{L}=\mathcal{O}(d)$, so that $W=\Veronese{n-1}{d}$.
Its assumptions are satisfied: $\mathcal{O}(d)$ is $d$-very ample, hence $(2k-1)$-very ample since $d\geq 2k-1$.
Moreover, $\dim_\mathbb{K} H=\binom{n-1+d}{d}$, which for $n=2$ equals $d+1$ and thus exceeds $2k$, since $d\geq 2k$ in this case, while for $n\geq 3$ there are already $n+\binom{n}{2}(d-1)\geq nd>kn$ monomials of degree $d$ in at most two of the variables.
(In the excluded case $n=2$, $d=2k-1$, the secant variety $\sigma_{k,\mathbb{C}}(\Veronese{1}{2k-1})$ is the whole space $\Proj^{2k-1}$.)
This yields the first equality.
The second one holds since subnetworks correspond to lower secants, i.e., $\varphi$ maps the subnetworks onto $\sigma_{k-1,\Real}^0(\Veronese{n-1}{d})$ (see Section~\ref{subsect: 3 Lives}).
\end{proof}

\section{Boundary} \label{sec:boundary}

Here, we will finally provide our description of neuromanifold boundaries: see Section \ref{sec:2neurons} for the case of 2 hidden neurons and Section \ref{sec:general}  for more hidden neurons. 
Before, we will need a final preparatory result to help us bound the Euclidean closure of the neuromanifold. 
We will do so in a constructive manner in Section \ref{subsect: Limits of Secants_Prelim}.

\subsection{Real Secant Points bounded through Osculating Spaces}
\label{subsect: Limits of Secants_Prelim}

As in Section \ref{sec:prelim}, we  work with a proper variety $X$ and a very ample sheaf $\mathcal{L}$ on it, giving rise to a closed immersion $\nu:X\hookrightarrow \Proj(\Gamma(X,\mathcal{L})^\vee)$, but here we restrict our base field to the real numbers $\mathbb{K}=\Real$. 
In order to easily talk about spans of osculating spaces of $W=\nu(X)$, whose orders have the right sum, we introduce the following notation \eqref{eq: condition s,p,m geq1; no k}, implicitly depending on an integer $k$ such that $k-1$ denotes the secant dimension:
\begin{equation}
\label{eq: condition s,p,m geq1; no k}
\tag{$\star$}
\begin{aligned}
    &s\in\mathbb N,\\
    & p_1,\dots,p_s\in W,
    \, m_1,\dots,m_s\in\mathbb N,\\
    &\text{satisfying } k=m_1+\dots+m_s.
\end{aligned}
\end{equation}
The goal of this section is to prove Proposition \ref{prop: EuclCl of real incidence contained in Osculating spans} below. It says that a limit-point of a real $k$-secant must lie inside some span of osculating spaces. 
The orders of these sum to $k$, where the contribution of an $m$-osculating space is $m+1$, just as in the definition of $k$-jet ampleness.

\begin{proposition}
\label{prop: EuclCl of real incidence contained in Osculating spans}
    Let $X$, $k$, $\mathcal{L}$, $\nu:X\hookrightarrow \Proj(\Gamma(X,\mathcal{L})^\vee)$ and $W$ be as above. Assume $\mathcal{L}$ is geometrically $(k-1)$-very ample. Then there is an inclusion of sets
    $$
        \EuclClosure{\sigma_{k,\Real}^0(W)} \subset
        \bigcup_{s, p_i, m_i \text{ with }\eqref{eq: condition s,p,m geq1; no k}} \Span(\Osculating{m_1-1}{p_1}{W},\dots, \Osculating{m_s-1}{p_s}{W}).
    $$
\end{proposition}

\begin{remark}
\label{rem: brk higher osculating order}
    In Corollary \ref{cor: tangent points are 2-limits} we have seen that points on tangents can be written as limits of 2-secants. Sadly, this generally does not carry over to higher osculating spaces and higher-dimensional secants. For the Veronese variety, which gives rise to the notion of symmetric rank, this can be seen using \cite[Theorem 1.1]{LandsbergTeitler2010} and the explicit description of osculating spaces from Proposition \ref{prop:Structure of Osculating spaces}. 
    As soon as $n\geq 3$ and $d\geq 4$, one can take linearly independent $f,g,h\in V$. Then $[f^{d-2}gh]\in \Osculating{2}{[f^d]}{\Veronese{n-1}{d}}$, but the cited theorem implies 
    $4= \brk_\mathbb{C} (f^{d-2}g h)\leq \brk_\Real (f^{d-2}g h),$ so that one needs at least 4-secants to approximate this element.
\end{remark}

While technical in places, our proof is constructive and gives a geometric meaning to $p_i$ and their associated multiplicities $m_i$. For this we use the \emph{(Nash) curve selection lemma} from real algebraic geometry. Informally it allows us to approximate points on the boundary or closure of a semi-algebraic set not just by a sequence, but by a nice curve running through it.

\begin{proposition}{\cite[Proposition 8.1.13]{BochnakCosteRoy1998}}
\label{prop: Nash curve selection}
    Let $A\subset \Real^n$ be a semi-algebraic set and $x\in \EuclClosure{A}$. Then there exists a Nash mapping (i.e., analytic and satisfying an algebraic equation) $\varphi:\EpsInterval\to \Real^n$ such that $\varphi(]0,\varepsilon[)\subset A$ and $\varphi(0)=x$.
\end{proposition}

The semi-algebraic set $A$ that we will apply it to is not just $\sigma_k^0(W)$, but the following semi-algebraic incidence set:
Writing $\hat W\subset \Real^{N+1}$ for the affine cone of the embedded projective $\Real$-variety, we consider
\begin{equation}
\label{eq: def of incidence of secant for Nash curve}
    \mathcal{I}=\{(p_1,\dots,p_k; x)\in \hat W^{k}\times H^\vee \mid x\in \langle p_1,\dots, p_k\rangle,\, p_i \text{ linearly independent}, \, \Vert p_i \Vert_2=1\},
\end{equation}
where we use the fact that $H=\Gamma(X,\mathcal{L})\cong \Real^{N+1}$ is a free $\Real$-module. 
Clearly, the image of the projection onto the last factor is the affine cone $\hat{\sigma}_k^0(\hat W)$.
We now show that the Euclidean closure of $\mathcal{I}$ surjects onto the Euclidean closure of $\hat{\sigma}_k^0(\hat W)$.
To see that, 
let $x$ belong to the latter Euclidean closure, and let $x_n \to x$ be a converging sequence in $\hat{\sigma}_k^0(\hat W)$.
Choose a corresponding sequence $(p_{n,1}, \ldots, p_{n,k};x_n) \in \mathcal{I}$.
Due to the compactness of $\{ p \in \hat{W}^k : \Vert p \Vert_2=1 \}$, 
there is a subsequence that converges to $(q_1, \ldots, q_k;x) \in \EuclClosure{\mathcal{I}}$. Hence, we indeed have that the projection onto the last factor is a surjection
\begin{equation*}
    \begin{aligned}
\EuclClosure{\mathcal{I}}\twoheadrightarrow \EuclClosure{\hat \sigma_k^0(\hat W)}.
    \end{aligned}
\end{equation*}

Let us now explain how to use Proposition \ref{prop: Nash curve selection} to reduce Proposition \ref{prop: EuclCl of real incidence contained in Osculating spans}.
Given some $x\in\EuclClosure{\sigma_k^0(W)}$ we find some $(\hat q_1,\dots,\hat q_k;\hat x)\in \EuclClosure{\mathcal{I}}$, where $\hat x$ is some lift of $x$ to the affine cone. By the Nash curve selection lemma we find a Nash curve $\varphi:\EpsInterval\to \Real^{(k+1)(N+1)}$ with the properties from the proposition. Taking the projections to each of the components we obtain Nash curves $\tilde q_1,\dots,\tilde q_k, \tilde y:\EpsInterval\to \Real^{N+1}$, which induce curves $q_i,y:\EpsInterval\to \Proj(H^\vee)$. 
Because $q_i(t)\in W(\Real)$ for all $t\in]0,\varepsilon[$, the real points of $W$ are cut out by polynomials and each $q_i$ is analytic, the identity theorem for analytic functions actually implies $q_i(t)\in W(\Real)$ for all $t\in\EpsInterval$.

Hence, to prove our desired result Proposition \ref{prop: EuclCl of real incidence contained in Osculating spans} it suffices to prove the following:

\begin{proposition}
\label{prop: limit point of secants in osculating}
    Using the notation from above, let $p_1,\dots,p_s\in W$ be the distinct points at $t=0$ of the curves $q_1,\dots,q_k$ and let $m_i$ denote the number of curves with $q_j(0)=p_i$.
    Then, under the assumptions of Proposition \ref{prop: EuclCl of real incidence contained in Osculating spans}, we have that
    $$x\in \langle \Osculating{m_1-1}{p_1}{W},\dots,\Osculating{m_s-1}{p_s}{W}\rangle. $$
\end{proposition}

Observe that the right-hand side is $\langle\nu(\bullet)\rangle$ applied to the closed subscheme $\nu^{-1}(p_1)^{(m_1-1)}\cup\dots\cup\nu^{-1}(p_s)^{(m_s-1)}$. 
In the proof of the proposition we will actually construct a zero-dimensional closed subscheme $Z\subset X$ of length $k$ and support consisting precisely of the $\nu^{-1}(p_i)$ such that the closed subscheme at $\nu^{-1}(p_i)$ records the infinitesimal structure of those curves with $q_j(0)=p_i$. 
To construct this closed subscheme, we use that the $q_j$ are analytic and take a detour over the ring of convergent power series $\Real\{t\}$ over $\Real$.
This way, an analytic curve $q:\EpsInterval\to W(\Real)$ gives rise to an $\Real\{t\}$-rational point of the pullback $W_{\Real\{t\}}$. 
We defer the details to Construction \ref{construction: Rt-point from analytic curve}, but let us denote the induced $\Real\{t\}$-map by $c(q):\Spec(\Real\{t\})\to W_{\Real\{t\}}$. 
Observe that it is a closed immersion since $W_{\Real\{t\}}$ is a separated $\Real\{t\}$-scheme and denote its image by $C(q)$.

Even without the construction of $C(q)$ it should not be surprising that its fiber over the special point of $\Real\{t\}$ corresponds to the point $q(0)$.
While for a concrete curve $q$ this is not too interesting, we consider this construction because the scheme-theoretic union of several such $\Real\{t\}$-points also records their infinitesimal interactions and retains it after taking the special fiber.
We now give the properties that we are going to use. We do not make an effort to state them in full generality.

\begin{lemma}
\label{lem: union of Rt-pts is finite flat}
    Let $s_1,\dots, s_\ell:\Spec(\Real\{t\})\to W_{\Real\{t\}}$ be rational $\Real\{t\}$-points with distinct images of their generic points. 
    Then the scheme theoretic union $Z=\cup_is_i(\Spec\Real\{t\})\to W_{\Real\{t\}}$ is finite flat of degree $\ell$ over $\Real\{t\}$.
\end{lemma}

\begin{proof}
    Note that the sections $s_i$ are all closed immersions, since $W_{\Real\{t\}}$ is a proper and thus separated $\Real\{t\}$-scheme. Hence also $Z$ is a closed subscheme of $W_{\Real\{t\}}$ and hence proper over $\Real\{t\}$. 
    Since $Z$ is a finite union of closed schemes consisting of finitely many points, $Z$ consists of finitely many points. Because proper morphisms are finite-type, $Z$ is quasi-finite over $\Real\{t\}$ and properness implies that it is finite.

To see that $Z$ is free consider the map of $\mathcal{O}_{W_{\Real\{t\}}}$-sheaves
\begin{equation}
\label{eq: Sheaves Z prod points}
    \mathcal{O}_Z\to \prod_{i=1}^\ell {(s_i)}_*\mathcal{O}_{\Spec \Real\{t\}}.
\end{equation}
Because $\mathcal{O}_Z$ is the quotient sheaf defined through the intersection of the ideal sheaves given by the $s_i$, one can check locally that this map is injective. 
On global sections we therefore obtain an injection
$A:=\mathcal{O}_Z(Z)\hookrightarrow \prod_{i=1}^\ell\Real\{t\}$. Since $\Real\{t\}$ is a dvr and hence PID, and $A$ a finite 
$\Real\{t\}$-module, $A$ is free.
After taking the (flat) basechange of \eqref{eq: Sheaves Z prod points} to $W_{\Real\{t\}_t}$ induced from the generic point of $\Real\{t\}$, we can apply the hypothesis that the $s_i$ are generically distinct, which implies that \eqref{eq: Sheaves Z prod points} is generically an isomorphism. 
In other words, $A\otimes_{\Real\{t\}}\Real\{t\}_t\cong \Real\{t\}_t^{\oplus \ell}$. Hence $A$ is free of degree $\ell$ and in particular flat.
\end{proof}

To remain in the notation of Lemma \ref{lem: union of Rt-pts is finite flat}, let us write $Z=\cup_i\, C(q_i)\hookrightarrow W_{\Real\{t\}}$ for the union of the subschemes induced by the curves. Note that we can apply the lemma, because the tuple $(q_1(t),\dots,q_k(t);y(t))$ lies in the (projectivization of) the incidence for $t\in]0,\varepsilon[$ and thus the analytic curves $q_i$ are linearly independent on an open, non-empty interval, hence also generically.
Since $\nu$ gives an isomorphism between $X$ and $W$ (and hence also their pullbacks), we can view $Z$ also as a closed subscheme of $X_{\Real\{t\}}$. 
Because $Z$ is finite free of degree $k$, we can define the linear span $\langle\nu(Z)\rangle$ similarly to before.
More precisely, writing $M_Z=\Gamma(Z,\mathcal{L}_{\Real\{t\}}|_Z)$ for the global sections, the restriction map
$H_{\Real\{t\}}=\Gamma(X_{\Real\{t\}}, \mathcal{L}_{\Real\{t\}})\to M_Z$
induces a map of projective spaces 
$\Proj(M_Z^\vee)\to \Proj(H_{\Real\{t\}}^\vee)$.
Well-definedness and compatibility of this map with the one induced on the special fiber are the first part of the following lemma.

\begin{lemma}
\label{lem: special fiber and span commute}
    In the notation of the above paragraph, because $\mathcal{L}$ is $k-1$ very ample, the restriction of global sections $H_{\Real\{t\}}\to M_Z$ is surjective and hence $\langle\nu(Z)\rangle$ is well-defined.
    Taking the special fiber satisfies $\langle\nu(Z)\rangle_0=\langle\nu(Z_0)\rangle$.
\end{lemma}

\begin{proof}
    Recall the classical short exact sequence
    $$0\to \Real\{t\}\overset{\cdot t}{\to} \Real\{t\}\to \Real\{t\}/(t)=:\kappa\to 0.$$
    Because $\mathcal{L}_{\Real\{t\}}$ is locally free and $X_{\Real\{t\}}$ is a flat $\Real\{t\}$-scheme as pullback of a flat scheme, we can tensor this SES with $\mathcal{L}_{\Real\{t\}}$ and remain exact. Moreover, since the units of adjunctions are natural, we can extend this to a commutative diagram of SES of $\mathcal{O}_{X_{\Real\{t\}}}$-sheaves
    \begin{equation*}
        \begin{tikzcd}
            0\ar[r] &
            \mathcal{L}_{\Real\{t\}}|_Z \ar[r, "\cdot t"] & 
            \mathcal{L}_{\Real\{t\}}|_Z \ar[r] &
            \mathcal{L}_{\kappa}|_{Z_0} \ar[r] &
            0 \\
            0\ar[r] & 
            \mathcal{L}_{\Real\{t\}} \ar[r, "\cdot t"] \ar[u] &
            \mathcal{L}_{\Real\{t\}} \ar[r] \ar[u] &
            \mathcal{L}_{\kappa} \ar[r] \ar[u] &
            0
        \end{tikzcd}
    \end{equation*}
    where also the first row remains exact as $Z$ is a closed subscheme of $X_{\Real\{t\}}$.
    Taking global sections, this induces a commutative diagram with injective rows
    \begin{equation}
    \label{diag: global sections pullback Z_0}
        \begin{tikzcd}
            M_Z\otimes_{\Real\{t\}}\kappa \ar[r, hook] &
            \Gamma(Z_0, \mathcal{L}_{\kappa}|_{Z_0})\\
            H_{\Real\{t\}}\otimes_{\Real\{t\}}\kappa \ar[r,hook] \ar[u] &
            \Gamma(X_\kappa, \mathcal{L}_{\kappa})
            \ar[u]
        \end{tikzcd}
    \end{equation}
    In fact, the first row is an isomorphism because $Z$ is affine and for the second row it suffices to see that $H^1(X_{\Real\{t\}},\mathcal{L}_{\Real\{t\}})\overset{\cdot t}{\to }H^1(X_{\Real\{t\}},\mathcal{L}_{\Real\{t\}})$ is injective. 
    Because $X_{\Real\{t\}}$ is a flat base change over affine bases, there is an isomorphism $H^1(X_{\Real\{t\}},\mathcal{L}_{\Real\{t\}})\cong H^1(X,\mathcal{L})\otimes_\Real\Real\{t\}$ (\cite[Lemma 02KH, (2)]{stacks-project}). 
    Injectivity now follows since this module has no $t$-torsion.
    
    Observe that the right-hand vertical map in \eqref{diag: global sections pullback Z_0} is surjective by our very ampleness assumption on $\mathcal{L}\cong \mathcal{L}_\kappa$.
    Hence also the left-hand vertical arrow is surjective and Nakayama's lemma implies that the restriction $H_{\Real\{t\}}\to M_Z$ was already surjective.
    This makes $\langle\nu(Z)\rangle$ well defined.

    The compatibility on special fibers is a simple consequence of diagram \eqref{diag: global sections pullback Z_0}.
\end{proof}

The last result we need splits $Z_0$ from above into the closed subschemes with support consisting of the different images $q_i(0)$.

\begin{lemma}
\label{lem: splitting of special fiber}
    Let $\{1,\dots, k\}=J_1\sqcup\dots\sqcup J_s$ be a partition of the indices such that $p_i=q_j(0)$ for $j\in J_i$ and all $p_i\in W$ are distinct and the $J_i$ are non-empty. Then under the running hypothesis of this section we can write the special fiber as
    $Z_0=\bigcup_{i=1}^s[\cup_{j\in J_i} C(q_j)]_0$.
\end{lemma}

\begin{proof}
    To prove the statement it suffices to consider two closed subschemes $A,B\hookrightarrow W_{\Real\{t\}}$ with disjoint support and prove $(A\cup B)_0=A_0\cup B_0$. 
    Since the underlying topological space of some $C(q_j)$ consists precisely of $q_j(0)$ and another point coming from the generic point in $\Spec(\Real\{t\})$, which are assumed to be distinct among the $q_j$, one sees that the $\cup_{j\in J_i}C(q_j)$ have disjoint supports for different $i$.
    Because the scheme-theoretic union is computed as intersection of the corresponding (quasi-coherent) ideal sheaves, the statement can be verified affine locally. 
    In such a neighbourhood $U=\Spec R$, $A$ and $B$ correspond to ideals $I$ and $J$. The assumption on disjoint supports translates to $I+J=R$, which yields $I\cap J=IJ$. 
    Locally, computing the pullbacks to the special fiber amounts to computing the extension ideals under a map $f:R\to R\otimes_{\Real\{t\}}\Real$. Because extension of ideals commutes with sums, the push forwards $I^e$ and $J^e$ remain coprime.
    Together with compatibility of extension and products, we obtain
    $(I\cap J)^e=(IJ)^e=I^eJ^e=I^e\cap J^e$, which proves our statement locally.
\end{proof}

Before we finally prove Proposition \ref{prop: limit point of secants in osculating}, let us outline how to obtain an $\Real\{t\}$-point from an analytic curve:
\begin{construction}
\label{construction: Rt-point from analytic curve}
    Let $q:\EpsInterval\to W(\Real)$ be an analytic curve. By the universal property of pullbacks, an $\Real\{t\}$-rational point $C(q)\hookrightarrow W_{\Real\{t\}}$ is equivalent to an $\Real$-map $\Spec(\Real\{t\})\to W$. 
    We first construct map $\Spec(\Real\{t\})\to \Proj(H^\vee)$, and then observe that its image is in $W$. 
    
    Write $0\neq\gamma\in H^\vee$ for a lift of $q(0)\in W(\Real)\subset \Proj(H^\vee)$, where we here interpret the projective space in the usual linear algebra sense. 
    Since $\gamma$ is nonzero, there exists some $v\in H$ such that $0\neq \gamma(v)=\ev_v(q(0))$. 
    Because $q$ and evaluation at $v$ are continuous, we can shrink $\varepsilon$ such that $\ev_v(q(t))\neq 0$ for all $t\in\EpsInterval$. Like here, we identify $H$ with its double dual whenever it makes notation more intuitive.
    Now $q$ induces a map $\Spec(\Real\{t\})\to D_+(v)\subset \Proj(H^\vee)\cong\homSpec(\Sym^*H)$ via the map of rings
    $$
        \Psi: (\Sym^* H)_{(v)}\to \Real\{t\}, 
        \quad \frac{w}{v}\mapsto 
        \left(t\mapsto  \frac{\ev_w(q(t))}{\ev_v(q(t))}\right), 
    $$
    where we identified $(\Sym^*H)_{(v)}\cong(\Sym^*\{\frac{w}{v}\mid w\in H\})/(\frac{v}{v}-1)$ and $\frac{w}{v}$ are formal symbols of a vector space isomorphic to $H$. For every $\frac{w}{v}$ and $t\in\EpsInterval$, $\Psi(\frac{w}{v})(t)$ is well-defined since we arranged for $\ev_v(q(t))\neq 0$  and it is independent of the lift of $q$ since any such lifts differ only by a cancelling scalars. One can see that $\Psi(\frac{w}{v})$ is an analytic map, for example by taking an analytic chart of $\Proj(H^\vee)$ around $q(t)$, which makes $\Psi(\frac{w}{v})$ into the composition of linear and analytic fractions, whose denominator does not vanish.
    
    If now $W\cap D_+(v)$ is cut out by homogeneous functions $F_i\in (\Sym^*H^{\vee\vee})_{(v)}$, then $q(t)\in W(\Real)\cap D_+(v)$ implies $0=F_i(q(t))=\Psi(F_i)(t)$ for all $t\in\EpsInterval$. Hence the identity theorem yields $\Psi(F_i)=0$, so that the induced map $\Spec(\Psi):\Spec(\Real\{t\})\to D_+(v)$ factors through $W\cap D_+(v)$.
\end{construction}
Note that since $W$ is proper and $\Real\{t\}$ a dvr with fraction field $L=\Real\{t\}_t$, there is a bijection of $\Real$-maps $\Spec(\Real\{t\})\to W$ and $\Spec(L)\to W$. 
Given a map $\Spec(L)\to W_L$, the special fiber of the extension to $\Spec(\Real\{t\})\to W_{\Real\{t\}}$ is also known as \emph{flat limit}.
One can check that the special fiber satisfies $C(q)_0= q(0)$.

\begin{proof}[Proof of Proposition \ref{prop: limit point of secants in osculating}]
    Let the curves $q_i$ and $y$ be as constructed before Proposition \ref{prop: limit point of secants in osculating}. Applying the above construction to these, we obtain closed subschemes $Z=\cup_i\,C(q_i)$ and $C(y)$.
    Since $y(t)\in \langle q_1(t),\dots,q_k(t)\rangle$ for $t\in]0,\varepsilon[$, this also translates to the generic fibers $C(y)_\eta\hookrightarrow\langle \nu(Z)\rangle_\eta$ and by closedness of the incidence of the Grassmannian also to $C(y)\hookrightarrow\langle \nu(Z)\rangle$.
    Note that here we implicitly used Lemma \ref{lem: union of Rt-pts is finite flat} to define the linear span, which is the reason that we assumed the $q_i(t)$ to be linearly independent.
    Taking special fibers we obtain
    \begin{equation}
    \label{eq: closure point in special fiber of span}
        x=y(0)=C(y)_0\hookrightarrow \langle \nu(Z)\rangle_0\overset{\text{Lem }\ref{lem: special fiber and span commute}}{=} \langle \nu(Z_0)\rangle.
    \end{equation} 
    By Lemma \ref{lem: splitting of special fiber} we can write $Z_0= \bigcup_{i=1}^s[\cup_{j\in J_i} C(q_j)]_0$, where the $J_i$ is the partition of the indices $\{1,\dots,k\}$ whose respective curves satisfy $q_j(0)=p_i$.
    Applying Lemma \ref{lem: nu span and union, intersection} (i) to the end of \eqref{eq: closure point in special fiber of span} we obtain $\langle Z_0\rangle=\sum_i\,\langle[\cup_{j\in J_i}C(q_j)]_0\rangle$, where $\sum$ denote the span of the linear subspaces.

    Since the degree of each union $\cup_{j\in J_i}C(q_j)$ is $m_i=|J_i|$ by Lemma \ref{lem: union of Rt-pts is finite flat}, also the degree of its special fiber is $m_i$. By definition of the $J_i$, the special fiber of each of these unions is supported precisely at $p_i$.
    Together this yields an inclusion 
    $\left[\cup_{j\in J_i}C(q_j)\right]_0\subset  p_i^{(m_i-1)}$ and we conclude
    \begin{equation*}
    x\in \langle Z_0\rangle=\sum_{i=1}^s \langle[\cup_{j\in J_i}C(q_j)]_0\rangle\subset \sum_{i=1}^s \Osculating{m_i-1}{p_i}{W}.\qedhere 
    \end{equation*}
\end{proof}

\begin{proof}[Proof of Proposition \ref{prop: EuclCl of real incidence contained in Osculating spans}]
    This follows from the discussion after Propositions \ref{prop: Nash curve selection} and  \ref{prop: limit point of secants in osculating}.
\end{proof}

\subsection{Two Hidden Neurons}\label{sec:2neurons}
Let us now start with the first description of a boundary of a neuromanifold. We begin with the case of $k=2$ hidden neurons. 
This corresponds to the second secant variety, which is often better behaved than higher secant varieties.
The main theorem of this subsection is the following:

\begin{theorem}
\label{thm: General Veronese lines}
    Given an MLP with layer widths $(n,2,1)$
    and activation function $\alpha(x)=x^d$ for $d\geq 3$, let
    $\mathcal{M}\subset\Proj^N$ be its neuromanifold, where $N=\binom{n-1+d}{n-1}-1$.
     Then, $\mathcal{M}$ and its relative boundary can be described as follows:
    \begin{thmenum}
        \item $\partial\Mcal = \bigcup_{x\in\Veronese{n-1}{d}} T_x\Veronese{n-1}{d}$,
        \item $\Mcal\cap\partial\Mcal = \Veronese{n-1}{d}$,
        \item  $\Mcal \setminus \partial \Mcal = \sigma_{2,\Real}^0(\Veronese{n-1}{d})\setminus\Veronese{n-1}{d}$.
    \end{thmenum}
\end{theorem}

Comparing with Corollary \ref{cor: sing neuromanifold}, we see that, whenever $n>2$ or $d>3$,  $\Mcal \cap \partial \Mcal$  coincides with the points on  $\Mcal$ that are singular on its Zariski closure, which are precisely the subnetworks of the MLP. 
In the excluded case $(n,d)=(2,3)$ (discussed in Example \ref{ex:RNC}), the Zariski closure is the smooth
space $\mathbb{P}^3$, while $\Mcal \cap \partial \Mcal$ is the twisted cubic curve consisting of subnetworks.

In the language of tensors, Theorem \ref{thm: General Veronese lines} describes the tensors of real Waring border rank at most two: $\Mcal \cap \partial \Mcal$ consists of tensors of rank at most one;
the relative interior consists of tensors of real Waring rank two;
the relative boundary points outside $\Mcal$  have real border rank two and real Waring rank greater than two. 
This is closely related to \cite[Theorem 4.3]{SeigalSturmfels2017}, where the authors investigate the \emph{algebraic} boundary, that is the Zariski-closure of the relative boundary.
 Theorem \ref{thm: General Veronese lines} (i) says that the relative boundary is already Zariski closed. We do not know whether this is the case for $k>2$.

In the proof of Theorem \ref{thm: General Veronese lines}, we will repeatedly use our identifiability results that tangents and secants do not intersect non-trivially. While a general statement of that is Corollary \ref{cor: identifiability for very ample and jet ample}, the reformulation of Remark \ref{rem: Reformulation identifiability k=2 Veronese} is precisely what we need here:

\begin{proof}
    \underline{\textit{Claim 1:}} $\bigcup_{x\in\Veronese{n-1}{d}}T_x\Veronese{n-1}{d}\subset \partial\Mcal$.\\
    Let $L$ be a tangent to $\Veronese{n-1}{d}$ at some point $p=[f^d]$ and let $q\in L\setminus\{p\}$. 
    By Corollary \ref{cor: tangent points are 2-limits} we have $q\in\EuclClosure{\Mcal}\subset \ZarClosure{\Mcal}$.
    But since $\Mcal=\sigma^0_2(\Veronese{n-1}{d})$ consists of points on honest secants, the identifiability result implies $q\notin \Mcal$.
    Hence $q\in \partial\Mcal$ and thus $L\setminus \{p\}\subset\partial\Mcal$.
    Because $p\in\mathcal{M}$ is contained inside the Euclidean boundary of $L\setminus\{p\}$ and $L\setminus\{p\}$ is contained in the complement of $\Mcal$, we conclude that $p\in\partial\Mcal$. Since $L$ and $p$ were arbitrary, Claim 1 follows.
    
    \smallskip \noindent
    \underline{\textit{Claim 2:}} Every point in $\Mcal\setminus \bigcup_{x\in\Veronese{n-1}{d}} T_x\Veronese{n-1}{d}$ is in the relative interior.\\
    Using Remark \ref{rem: Reformulation identifiability k=2 Veronese} b), this reduces to show that $\mathcal{M}\setminus\Veronese{n-1}{d}$ is in the relative interior of $\mathcal{M}$ in $\ZarClosure{\Mcal}=\sigma_2(\Veronese{n-1}{d})$.
    Let $p\in\Mcal\setminus\Veronese{n-1}{d}$ be on the secant through $q_1\neq q_2\in\Veronese{n-1}{d}$. In the notation of §\ref{subsect: 3 Lives}, we can write $q_i=[f_i^d]$, $f_i\in V$, where $V$ is an $n$-dimensional vector space and $p=[c_1f_1^d+c_2f_2^d]$ for some $c_1,c_2\in\Real$.
    We show that the canonical map $\varphi:\Real^2\times V^2\to\Sym^d(V),(a_1,a_2;g_1,g_2)\mapsto \left(a_1g_1^d+a_2g_2^d\right)$ is locally surjective onto the affine cone of $\sigma_2(\Veronese{n-1}{d})$ at $(c_1,c_2;f_1,f_2)$. 
    Terracini's Lemma \cite[Chapter V, 1.4 Prop. a)]{Zak1993} together with the proof given in \cite[Lemma 2.13]{BernardiCarliniCatalisanoGimiglianoOneto2018} implies the inclusions
    \begin{equation}
    \label{eq: Terracini 2 incl; incl image of jacobian}
        T_p\,\sigma_2(\Veronese{n-1}{d})\supset \langle T_{q_1}\Veronese{n-1}{d}, T_{q_2}\Veronese{n-1}{d}\rangle \subset \operatorname{im}\left(J\varphi(c_1,c_2;f_1,f_2)\right).
    \end{equation}
    By Remark \ref{rem: Reformulation identifiability k=2 Veronese} c) and facts from linear algebra, the dimension of the center term is $2n-1$, which can be checked to be exactly the expected dimension of the secant variety. 
    By the Alexander-Hirschowitz theorem \cite{AlexanderHirschowitz1995} this is also the true dimension.
    Because $p\in\sigma_2(\Veronese{n-1}{d})\setminus\Veronese{n-1}{d}$ and $d\geq3$, Corollary \ref{cor: smooth points of secant variety} implies that $p$ is a smooth point in $\sigma_2(\Veronese{n-1}{d})$. 
    Thus, by dimension reasons, the left-hand inclusion in \eqref{eq: Terracini 2 incl; incl image of jacobian} is an equality and hence $\varphi$ is locally surjective onto $\sigma_2(\Veronese{n-1}{d})$, which proves Claim 2. 
    
    \smallskip
    Let us now combine Claims 1 and 2. Writing $\operatorname{Int}(\Mcal)$ for the relative interior of $\Mcal$, general topology gives
    $$
        \operatorname{Int}(\Mcal)=
        \Mcal\setminus\partial\Mcal 
        \overset{\text{Claim 1}}{\subset} 
        \Mcal\setminus\bigcup_{x\in\Veronese{n-1}{d}} T_x\Veronese{n-1}{d}
        \overset{\text{Claim 2}}\subset \operatorname{Int}(\Mcal).
    $$
    Hence we actually have equalities and (iii) follows from Remark \ref{rem: Reformulation identifiability k=2 Veronese} b).
    
    We can now combine this with Proposition \ref{prop: EuclCl of real incidence contained in Osculating spans}, where the right-hand side of that proposition reduces to unions over $2$-secants and tangent spaces. Together with Claim 1, we can write
$$
    \bigcup_{x\in\Veronese{n-1}{d}}T_x\Veronese{n-1}{d}
    \overset{\text{Claim 1}}{\subset} \partial \Mcal
    =\EuclClosure{\Mcal}\setminus\operatorname{Int}(\EuclClosure{\Mcal})
    \overset{\text{Prop. \ref{prop: EuclCl of real incidence contained in Osculating spans}}}{\underset{\text{and (iii)}}\subset}
    \bigcup_{x\in\Veronese{n-1}{d}}T_x\Veronese{n-1}{d},
$$
where the last inclusion uses (iii), the cited proposition and implicitly also Remark \ref{rem: Reformulation identifiability k=2 Veronese}. 
Now, (i) follows directly and (ii) follows from this and Remark \ref{rem: Reformulation identifiability k=2 Veronese}.
\end{proof}

\subsection{More Hidden Neurons} \label{sec:general}

Here, we give our description of the relative boundary of the neuromanifold for shallow MLPs with $k>2$ hidden neurons. 
For that, recall the shorthand \eqref{eq: condition s,p,m geq1; no k} from the beginning of Section \ref{subsect: Limits of Secants_Prelim}, where here $\Veronese{n-1}{d}$ will take the role of $W$.
We will also use the following extension of \eqref{eq: condition s,p,m geq1; no k}: 
\begin{equation}
    \label{eq: cond s,p,m; some geq2}
    \tag{$\star+$}
    s,p_i,m_i \text{ satisfy }\eqref{eq: condition s,p,m geq1; no k} \text{ and additionally $m_i\geq2$ for some } i.
\end{equation}

\begin{theorem}
\label{thm: General Veronese spaces}
    Given an MLP with layer widths $(n,k,1)$ and activation function $\alpha(x)=x^d$ for $d\geq 2k-1$, let $\mathcal{M}\subset\Proj^N$ be its neuromanifold, where $N=\binom{n-1+d}{n-1}-1$.
    Then $\Mcal$ and its relative boundary can be described as follows:
    \begin{thmenum}
        \item $\partial\Mcal = \EuclClosure{\Mcal}\cap 
        \bigcup_{s,\, p_i,\,m_i \text{ satisfying }\eqref{eq: cond s,p,m; some geq2}} 
        \Span(\Osculating{m_1-1}{p_1}{\Veronese{n-1}{d}},\dots, \Osculating{m_s-1}{p_s}{\Veronese{n-1}{d}})$, 
        \item $\Mcal\cap\partial\Mcal=\sigma^0_{k-1,\Real}(\Veronese{n-1}{d})$,
        \item $\Mcal\setminus\partial\Mcal =
        \sigma_{k,\Real}^0(\Veronese{n-1}{d})\setminus\sigma_{k-1,\Real}^0(\Veronese{n-1}{d})$.
    \end{thmenum}
\end{theorem}

Observe that taking the intersection with $\EuclClosure{\Mcal}$ in (i) is necessary.
In the language of tensors, Remark \ref{rem: brk higher osculating order} gives an example of a tensor that is contained in the union of spans of osculating spaces but not in the Euclidean closure.

\begin{corollary}
    Combining Theorems \ref{thm: General Veronese lines} and \ref{thm: General Veronese spaces} with Corollary \ref{cor: sing neuromanifold}, we conclude, 
    whenever $(n,d)\neq(2,2k-1)$,  that 
    \begin{align}
      \Mcal\cap\partial\Mcal = \Mcal \cap\operatorname{Sing}\big(
        \ZarClosure{\Mcal}
        \big).
    \end{align}
    These points are precisely the functions parametrized by subnetworks of the MLP.

    In the excluded case $(n,d)=(2,2k-1)$, the Zariski closure $\overline{\Mcal}^{\mathrm{Zar}}=\mathbb{P}^{2k-1}$ is smooth, while $\Mcal\cap\partial\Mcal$ still consists of the subnetworks of the MLP.
\end{corollary}

\begin{proof}[Proof of Theorem \ref{thm: General Veronese spaces}]
    We generalize the proof of Theorem \ref{thm: General Veronese lines}.

    \smallskip \noindent
    \textit{\underline{Claim 1:}} $\EuclClosure{\Mcal}\cap\bigcup_{s,\, p_i,\,m_i \text{ with }\eqref{eq: cond s,p,m; some geq2}}\Span(\Osculating{m_1-1}{p_1}{\Veronese{n-1}{d}},\dots,\Osculating{m_s-1}{p_s}{\Veronese{n-1}{d}}) \subset\partial\Mcal$. \\
    Let $p$ be a point in the left-hand side. In the notation from the claim, we can assume without loss of generality that $m_1\geq2$.
    First, consider the case $p\notin \langle p_1,\dots,p_s\rangle$.
    In this case, Corollary \ref{cor: identifiability for very ample and jet ample} yields that $p$ cannot be contained in any other $k$-secant space, so that $p\notin\Mcal$. But since $p\in\EuclClosure{\Mcal}$ by assumption, we conclude $p\in\partial\Mcal$.
    
    Otherwise, assume $p\in\langle p_1,\dots,p_s\rangle$. Then 
    $$\text{span}(T_{p_1}\Veronese{n-1}{d},p_2,\dots,p_s)\setminus\langle p_1,\dots,p_s\rangle\subset \EuclClosure{\Mcal}\setminus\Mcal,$$
    which can be seen from Corollary \ref{cor: tangent points are 2-limits} and another use of Corollary \ref{cor: identifiability for very ample and jet ample}.
    Importantly for us, $p$ is in the Euclidean boundary of this set, thereby showing that any open neighbourhood of $p\in\Mcal$ has non-trivial intersection with $\ZarClosure{\mathcal{M}}\setminus\Mcal$.

    \smallskip \noindent
    \textit{\underline{Claim 2:}} Every point in $\Mcal\setminus\sigma_{k-1}(\Veronese{n-1}{d})$ is in the relative interior.\\
    Let $p\in\Mcal\setminus\sigma_{k-1}(\Veronese{n-1}{d})$ be on the secant spanned by $q_1,\dots,q_k\in\Veronese{n-1}{d}$; by assumption they are distinct.
    Write $q_i=[f_i^d]$ for linear forms $f_i\in V$ and $p=[\sum_i c_if_i^d]$ for $c_i\in\Real$. We argue again that 
    $$\varphi:\Real^k\times V^k\to\Sym^d(V), \;
    (a_1,\dots,a_k;g_1,\dots, g_k)\mapsto \sum_{i=1,\dots,k} a_ig_i^d$$
    is locally around $(c_1,\dots,c_k;f_1,\dots,f_k)$ surjective onto (the affine cone) of $\sigma_k(\Veronese{n-1}{d})$. Like in the proof of Theorem \ref{thm: General Veronese lines}, we have now two inclusions
    \begin{equation}
    \label{eq: Tang supset terracini subset jacobian}
        T_p\sigma_k(\Veronese{n-1}{d})\supset
        \big\langle T_{q_1}\Veronese{n-1}{d},\dots, T_{q_k}\Veronese{n-1}{d} \big\rangle\subset
        \operatorname{im}\big(J\varphi (c_i;f_i)\big),
    \end{equation}
    one given by the statement of Terracini's Lemma (eg. \cite[Chapter V, 1.4 Prop a)]{Zak1993}) and the other one from its proof given in \cite{BernardiCarliniCatalisanoGimiglianoOneto2018}.
    Because $d\geq 2k-1$ and the $q_i$ are distinct, we can apply Corollary \ref{cor: identifiability for very ample and jet ample} (ii) repeatedly with the multiplicities $m_i=2$ to see that the (projective) dimension of the space in the middle is $kn-1$, so the expected one. 
    (Note that we use here that $\Veronese{n-1}{d}$ comes from a $d$-jet ample bundle.)
    Since $p$ is not on any $k-1$ secant, Corollary \ref{cor: smooth points of secant variety} yields that $p$ is a smooth point of $\sigma_k(\Veronese{n-1}{d})$.
    Together with the Alexander-Hirschowitz theorem \cite{AlexanderHirschowitz1995}, we conclude that the left inclusion of \eqref{eq: Tang supset terracini subset jacobian} is an equality and hence $\varphi$ is locally surjective.
    Since $\varphi$ is precisely the parametrization map of the neuromanifold, $\Mcal$ contains a (relative) open neighbourhood of $p$ inside $\sigma_k(\Veronese{n-1}{d})$.
    \smallskip
    
    One can now derive (iii), (i) and (ii) in precisely the same way as in Theorem \ref{thm: General Veronese lines} when one replaces the usage of Remark \ref{rem: Reformulation identifiability k=2 Veronese} by the more general Corollary \ref{cor: identifiability for very ample and jet ample} and the fact that $\Veronese{n-1}{d}$ is defined through a $2k-1\leq d$-jet ample bundle.
\end{proof}

\section{Conclusion and Future Work}
This is a first article systematically characterizing boundaries of neuromanifolds of nonlinear neural networks. 
Describing the boundaries of various network architectures (incl. which boundary points lie on the neuromanifold and which do not) would be a crucial ingredient for a geometric comparison of different architectures.
Beyond the shallow monomial MLPs investigated in this article, a complete boundary description is only known for linear and monomial convolutional neural networks \cite{kohn2024function,KohnMerkhMontufarTrager2022,shahverdi2024geometryoptimizationpolynomialconvolutional}.
In particular, it would be interesting to characterize the boundary of deep MLPs with general polynomial activations.
Furthermore, when approximating arbitrary deep networks with polynomial ones (as in the spirit of neuroalgebraic geometry), it would be interesting to analyze how boundary and singular points behave in the limit.

From the deep learning perspective, it would be important to better understand the trade-offs boundary parts (inside and outside the neuromanifold) bring to training and learning. 
For that, we suggest studying the exposedness notions from Section \ref{sec:voronoi}.
These notions provide a static and geometric way to explain the implicit bias of neural networks to their subnetworks.
It would be interesting to compare  our geometric notions with generalization error bounds and to combine our static ansatz with a study of dynamics in order to investigate related phenomena, such as the edge of stability.

From the perspective of real algebraic geometry, this article shows how complicated neuromanifolds of deep polynomial MLPs are expected to be, as already the case of shallow monomial MLPs corresponds to secant varieties of Veronese varieties, for which we do not yet have a complete understanding of their singularities. 
Similarly, an improved description of the relative boundary of the real semialgebraic  secant sets in Theorem \ref{thm: General Veronese spaces} (i) would be desirable. 
For instance, we do now know whether that boundary is Zariski closed, or what could be meaningful defining equations for it.

\section*{Declarations}
We have used AI tools for literature search, writing the publicly accessible code for our experiment, and generalizing and iterating on human ideas for some of the proofs.
The authors assume responsibility for all content.

\section*{Acknowledgements}
We are grateful to {\'A}lvaro Ribot, Anna Seigal, and Vahid Shahverdi for discussions on this topic. 
TG and KK were supported by Göran Gustafsson Stiftelser.
KK was also supported by the Wallenberg AI, Autonomous Systems and Software Program (WASP) funded by the Knut and Alice Wallenberg Foundation.
GLM was supported by the AI4S initiative funded by the Knut and Alice Wallenberg Foundation. 

\printbibliography

\end{document}